\documentclass[10pt,reqno]{amsart}

\usepackage[dvipsnames]{xcolor}
\usepackage{amsmath,amssymb,amsthm,amsfonts,enumerate,tikz,bm}
\usepackage{mathrsfs,mathtools}
\usetikzlibrary{matrix,arrows,positioning,calc}
\usepackage[all]{xy}
\usepackage[bookmarksnumbered,colorlinks]{hyperref}
\usepackage{url}
\numberwithin{equation}{section}
\usepackage{graphicx}
\usepackage[T1]{fontenc}
\usepackage{textcomp}
\usepackage{palatino,helvet}

\usepackage{footmisc}
\usepackage{tikz-cd}
\usepackage{orcidlink}

\newtheorem{definition}{Definition}[section]
\newtheorem{remark}[definition]{Remark}

\newtheorem{theorem}[definition]{Theorem}
\newtheorem{proposition}[definition]{Proposition}
\newtheorem{lemma}[definition]{Lemma}

\newtheorem{question}[definition]{Question}
\newtheorem{notation}[definition]{Notation}
\newtheorem{setting}[definition]{Setting}
\theoremstyle{remark}

\usepackage{paralist}

\usepackage{scrextend}
\deffootnote{2em}{0em}{\thefootnotemark\quad}

\newcommand{\Ext}{\mathrm{Ext}}
\newcommand{\Tor}{\mathrm{Tor}}
\newcommand{\Hom}{\mathrm{Hom}}
\newcommand{\Mod}{\mathsf{Mod}}

\usepackage{latexsym,amssymb,amscd} 
\usepackage{amsmath}
\usepackage[all]{xypic}
\usepackage{amsthm}

\counterwithout{equation}{section}

\begin{document}
\title[A negative answer to a question on parameterized coherency of rings]{A negative answer to a question on parameterized coherency of rings}
\author{Carlos E. Parra\orcidlink{0000-0003-1540-1547}}
\address[C. E. Parra]{Instituto de Ciencias F\'i­sicas y Matem\'aticas. Universidad Austral de Chile. Valdivia, Chile}
\email{carlos.parra@uach.cl}

\author{Rafael Parra\orcidlink{0009-0000-6176-8564}}
\address[R. Parra]{Instituto de Matem\'atica y Estad\'istica ``Prof. Ing. Rafael Laguardia''. Facultad de Ingenier\'ia. Universidad de la Rep\'ublica. CP11300. Montevideo, Uruguay}
\email{rparra@fing.edu.uy}

\author{Marco A. P\'erez\orcidlink{0000-0002-8244-6983}}
\address[M. A. P\'erez]{Instituto de Matem\'atica y Estad\'istica ``Prof. Ing. Rafael Laguardia''. Facultad de Ingenier\'ia. Universidad de la Rep\'ublica. CP11300. Montevideo, Uruguay}
\email{mperez@fing.edu.uy}
\thanks{2020 MSC: 16E65; 16E50; 16E60; 18E40; 18G25}
\thanks{Key Words: (weakly) $n$--coherent ring; (weakly) $n$--hereditary ring; (weakly) $n$--regular ring; finitely $n$--presented ideal}


\begin{abstract} 
The notion of commutative $n$--coherent ring was introduced by Costa in 1994. Namely, a commutative ring $R$ is $n$--coherent if every $R$-module admitting an $n$--presentation also admits an ($n$+1)--presentation. In particular, $0$--coherent rings and $1$--coherent rings coincide with the concepts of Noetherian and coherent rings, respectively. On the other hand, it is well known that a ring $R$ is Noetherian (resp., coherent) if, and only if, every ideal of $R$ is finitely generated (resp., every finitely generated ideal of $R$ is finitely presented). 

In 1997, Dobbs, Kabbaj and Mahdou posed the following question in their paper ``\emph{$n$--coherent rings and modules}'': If every ideal of $R$ having an ($n$-1)--presentation admits an $n$--presentation, is then $R$ an $n$--coherent ring?

The purpose of the present paper is to answer this question in the negative. Specifically, we provide for $n = 2,\,3$ examples of non--$n$--coherent commutative rings in which the only ideals with an ($n$-1)--presentation are either $0$ or the ring itself. It then makes sense to consider the class of rings in which every ideal of $R$ having an ($n$-1)--presentation admits an $n$--presentation. We shall call these rings \emph{weakly $n$--coherent rings}, and characterize them by means of homological properties of the right Ext-orthogonal and left Tor-orthogonal complements of the set $$\{ R / I \ \text{:} \ \text{$I$ is a finitely ($n$-1)--presented left ideal of $R$} \}.$$ Moreover, we provide some sufficient conditions under which weakly $n$--coherent rings are $n$--coherent, and also study weaker versions of $n$--hereditary and $n$--regular rings.  
\end{abstract}  
\maketitle


\setcounter{tocdepth}{1}
\tableofcontents


\section*{Introduction}

The importance of Noetherian and coherent rings in commutative and non-commutative algebra is very well known due to the immense variety of examples of these classes of rings, but also to the fact that over these rings one has interesting outcomes for modules satisfying a simple finiteness condition, like for instance the possibility of constructing a resolution by finitely generated projective modules for any ideal or any finitely generated module (if the ring is left Noetherian) or for any finitely generated ideal or any finitely presented module (if the ring is coherent). Recall that a ring $R$ is left Noetherian (resp., left coherent) if, and only if, every left ideal of $R$ is finitely generated (resp., every finitely generated left ideal of $R$ is finitely presented). So Noetherian and coherent rings are defined in terms of finiteness conditions on their ideals, but they can also be defined in terms of these conditions at the level of modules. Indeed, a ring $R$ is left Noetherian if, and only if, every finitely generated left $R$-module is finitely presented, and $R$ is left coherent if, and only if, every finitely presented left $R$-module is finitely $2$--presented. 

\emph{Finitely $2$--presented} left $R$-modules are generalizations of the notions of finitely generated and finitely presented modules. These are defined as those modules $M$ for which there is an exact sequence of the form
\[
R^{m_2} \to R^{m_1} \to R^{m_0} \to M \to 0,
\]
where $m_0$, $m_1$ and $m_2$ are non-negative integers. Proceeding recursively, a left $R$-module $M$ is \emph{finitely $n$--presented} if there exists an exact complex of the form
\[
R^{m_n} \to R^{m_{n-1}} \to \cdots \to R^{m_2} \to R^{m_1} \to R^{m_0} \to M \to 0,
\]
where each $m_i$ is a non-negative integer. This notion can be traced back to Bourbaki \cite{bourbaki}. Clearly, finitely $0$--presented and finitely $1$--presented modules coincide with finitely generated and finitely presented modules, respectively. 

The previous parameterized families of finitely generated modules can be used to propose generalizations of coherent, semi--hereditary and von Neumann regular rings. In 1994, Costa in his paper \cite{Costa94} defined \emph{$n$--coherent rings} as those commutative rings $R$ over which every finitely $n$--presented $R$-module is finitely ($n$+1)--presented. These rings have been widely studied and characterized in \cite{BP17,Zhu2012}, for instance, even in the non-commutative case. One of these characterizations says that a ring is left $n$--coherent if, and only if, the class $\mathsf{FP}_n(R)$ of finitely $n$--presented left $R$-modules is closed under kernels of epimorphisms between its objects. There are other descriptions of these rings involving properties of the right Ext-orthogonal and left Tor-orthogonal complements of $\mathsf{FP}_n(R)$. However, there are no known characterizations of $n$--coherence exclusively in terms of finiteness conditions on ideals. Specifically, following the descriptions of left Noetherian and left coherent rings mentioned at the very beginning, a natural question is whether a ring is left $n$--coherent provided that every finitely ($n$-1)--presented left ideal of $R$ is finitely $n$--presented. This question was first formulated by Dobbs, Kabbaj and Mahdou in \cite{DKM97}, and it has remained open to this day. The challenge posed by this problem is related to the lack of certain properties valid for finitely generated and finitely presented modules and ideals, which do not hold in general for the classes of modules and ideals with $n$--presentations. For example, every module is a directed union of its finitely generated submodules, and a direct limit of finitely presented modules. Furthermore, it is difficult to guarantee the existence of finitely $n$--presented ideals for $n \geq 1$ besides the trivial ones or those induced by idempotent elements.

The main purpose of the present paper is to provide a negative answer to the previous question, providing two examples of non--$n$--coherent rings in which every finitely ($n$-1)--presented left ideal is finitely $n$--presented, for $n = 2, 3$. From our arguments in these two cases, we expect that it is also possible to build similar examples for each $n > 3$. 

From the existence of the examples mentioned above, it makes sense to propose a new class of rings in which finiteness conditions are considered only at the level of ideals. We shall say that a ring $R$ is \emph{left weakly $n$--coherent} if every finitely ($n$-1)--presented left ideal of $R$ is finitely $n$--presented. The second purpose of this paper is to provide characterizations of these rings, and to look for conditions under which left weakly $n$--coherent rings are left $n$--coherent. We also propose and study the notions of \emph{left weakly $n$--hereditary} and \emph{left weakly $n$--von Neumann regular rings}, as generalizations of left semi--hereditary and von Neumann regular rings in terms of finiteness conditions of ideals. The examples mentioned in the previous paragraph also show that there are left weakly $n$--hereditary rings which are not left $n$--hereditary (in the sense of \cite{BravoParra}), and left weakly $n$--von Neumann regular rings which are not $n$--regular (in the sense of \cite{Zhu2012}).


\subsection*{Organization and main results}

In Section \ref{sec:prelims} we recall the necessary preliminary notions for the rest of the paper, concretely, (co)torsion pairs, duality pairs, and (co)tilting modules. 

Section \ref{sec:wn-coh-her-reg} is devoted to introducing the classes of left weakly $n$--coherent, left weakly $n$--hereditary and left weakly $n$--von Neumann regular rings. We also present the three open questions addressed in this paper, about the existence of weakly $n$--coherent rings which are not $n$--coherent (Question \ref{q:ncoh}), of weakly $n$--hereditary rings which are not $n$--hereditary (Question \ref{q:nher}), and of weakly $n$--von Neumann regular rings which are not $n$--regular (Question \ref{q:nreg}).

Answering the previous three questions is the main goal of Section \ref{sec:counter}. For $n = 2$ and $n = 3$, we construct examples of (commutative) non--$n$--coherent rings $R_n$ in which the only finitely ($n$-1)--presented ideals of $R_n$ are $0$ and $R_n$ itself. Since every $n$--regular ring is $n$--hereditary, and the latter rings in turn are $n$--coherent, these examples settle Questions \ref{q:ncoh}, \ref{q:nher} and \ref{q:nreg}. The setting for the construction of these examples will be quotients of polynomial rings $S_n$ of countably many variables with coefficients in the field $\mathbb{F}_2$ of integers modulo $2$, divided by ideals $J_n$ generated by specific  homogeneous polynomials of degree $2$. Choosing carefully the generators of $J_n$ allows us to show, after proving some technical lemmas, that $R_n \coloneqq S_n / J_n$ is not $n$--coherent (see Theorem \ref{thm:no-i-coh}), and that every finitely ($n$-1)--presented ideal of $R_n$ is $0$ or $R_n$ (see Theorem \ref{thm:debil2}). As we shall point out in Remark \ref{rmk:table} and in the comments afterwards, one of the main difficulties to construct examples of weakly $n$--coherent rings which are not $n$--coherent is the fact that non-cyclic finitely presented ideals are difficult to find. This is described in detail in Theorem \ref{thm:characterization_ideal_FP}. Furthermore, motivated by this result, we explore finiteness conditions in weakly $n$--coherent domains, and show in Proposition \ref{prop:torsion-free} that over such rings the torsion--free finitely $n$--presented modules with two generators are actually finitely ($n$+1)--presented (in other words, finiteness conditions on ideals are transferred to a certain class of torsion--free finitely generated modules). This result is related to a positive answer to Question \ref{q:ncoh} given in \cite{DKMS99} for domains satisfying certain conditions. 

Cyclic modules are important in the present paper since one can note that a ring is left weakly $n$--coherent if, and only if, every cyclic finitely $n$--presented left $R$-module is finitely ($n$+1)--presented. In Section \ref{sec:relative_flat_inj} we study the general properties of the right Ext-orthogonal and left Tor-orthogonal complements of the class $\mathsf{c.FP}_n(R)$ of cyclic finitely $n$--presented left $R$-modules. Left $R$-modules in $\mathsf{BI}_n(R) \coloneqq [\mathsf{c.FP}_n(R)]^{\perp_1}$ and right $R$-modules in $\mathsf{BF}_n(R^{\rm op}) \coloneqq {}^{\top_1}[\mathsf{c.FP}_n(R)]$ will be called \emph{Baer FP${}_n$-injective} and \emph{Baer FP${}_n$-flat} modules, respectively. Among other properties, we show in Proposition \ref{prop:properties_Baer_injective_flat} that, for $n \geq 2$, $(\mathsf{BF}_n(R^{\rm op}),\mathsf{BI}_n(R))$ and $(\mathsf{BI}_n(R),\mathsf{BF}_n(R^{\rm op}))$ are duality pairs whose halves are closed under (co)products. 

Finally, Section \ref{sec:characterizations} is devoted to characterizing the classes of weakly $n$--coherent, weakly $n$--hereditary and weakly $n$--von Neumann regular rings for $n \geq 2$. These characterizations are stated in terms of properties of the classes $\mathsf{BI}_n(R)$ and $\mathsf{BF}_n(R^{\rm op})$. Specifically, in Proposition \ref{prop:almost_eq} we prove that a ring is left weakly $n$--coherent if, and only if, $\mathsf{BI}_n(R) = \mathsf{BI}_{n+1}(R)$ (or equivalently, $\mathsf{BF}_n(R^{\rm op}) = \mathsf{BF}_{n+1}(R^{\rm op})$). Regarding left weakly $n$--hereditary rings, these are characterized in Proposition \ref{theo:description_wnhereditary} as those rings $R$ such that $\mathsf{BI}_n(R)$ is closed under quotients, which is in turn equivalent to requiring that $\mathsf{BF}_n(R^{\rm op})$ is closed under submodules. Left weakly $n$--von Neumann regular rings, on the other hand, are described in Proposition \ref{theo:description_wnregular} as  left weakly $n$--hereditary rings which in addition satisfy ${}_R R \in \mathsf{BI}_n(R)$, or as left weakly $n$--coherent rings such that the containment $\mathsf{BI}_n(R) \supseteq \mathsf{FP}_n(R)$ holds. In the last part of this section, we mention some sufficient conditions under which weakly $n$--coherent, weakly $n$--hereditary and weakly $n$--von Neumann regular rings are $n$--coherent, $n$--hereditary and $n$--regular, respectively.


\section{Preliminaries}\label{sec:prelims}


\subsection*{Notations}

Throughout, given an integer $i \in \mathbb{Z}$, we shall consider the set 
\[
\mathbb{Z}_{\geq i} \coloneqq \{ m \in \mathbb{Z} \ \text{ : } \ m \geq i \}.
\] 
Given a non-trivial associative ring $R$ with identity (so $1_R \neq 0_R$), we denote by $\Mod(R)$ and $\Mod(R^{\rm op})$ the categories of (unital) left and right $R$-modules and $R$-homomorphisms, respectively. We shall simply say ``$R$-modules'' when referring to left $R$-modules, and right $R$-modules will be $R^{\rm op}$-modules. Ideals of a ring $R$ are left ideals, while right ideals will be ideals in the opposite ring $R^{\rm op}$. If two $R$-modules $M$ and $N$ are isomorphic, we use the notation $M \simeq N$. On the other hand, $F \cong G$ denotes the existence of a natural isomorphism between two functors $F$ and $G$ sharing the same domain and codomain category. Monomorphisms and epimorphisms may be denoted by $\rightarrowtail$ and $\twoheadrightarrow$, respectively. If $I$ is a left or right ideal of $R$, and $N$ is a submodule of $M$, sometimes we may use the notations $I \lhd R$ and $N \leq M$. 

Let us recall below some concepts from relative homological algebra that will be used throughout the paper.


\subsection*{Cotorsion pairs}

Two classes $\mathsf{A,B} \subseteq \Mod(R)$ form a \emph{cotorsion pair} $(\mathsf{A,B})$ if
\begin{align*}
\mathsf{A} & = {}^{\perp_1}\mathsf{B} \coloneqq \{ M \in \Mod(R) \ \text{:} \ \text{Ext}^1_R(M,B) = 0 \text{ for every } B \in \mathsf{B} \}, \\
\mathsf{B} & = \mathsf{A}^{\perp_1} \coloneqq \{ N \in \Mod(R) \ \text{:} \ \text{Ext}^1_R(A,N) = 0 \text{ for every } A \in \mathsf{A} \}.
\end{align*}

A cotorsion pair $(\mathsf{A,B})$ is \emph{cogenerated} by a class $\mathsf{S} \subseteq \Mod(R)$ if $\mathsf{B} = \mathsf{S}^{\perp_1}$. If $\mathsf{S}$ is a set, then Eklof and Trlifaj's theorem \cite[Thm. 10]{ET01} guarantees that $(\mathsf{A,B})$ is \emph{complete}, which means that for every $M \in \Mod(R)$ there are short exact sequences $B' \rightarrowtail A \twoheadrightarrow M$ and $M \rightarrowtail B \twoheadrightarrow A'$ with $A, A' \in \mathsf{A}$ and $B, B' \in \mathsf{B}$. The morphisms $A \twoheadrightarrow M$ and $M \rightarrowtail B$ are particular examples of approximations. Indeed, given a class $\mathsf{X} \subseteq \Mod(R)$ and $M \in \Mod(R)$, an $R$-homomorphism $\varphi \colon X \to M$ with $X \in \mathsf{X}$ is an \emph{$\mathsf{X}$-pre-cover} (or a \emph{right $\mathsf{X}$-approximation}) of $M$ if for every $R$-homomorphism $\varphi' \colon X' \to M$ with $X' \in \mathsf{X}$ there exists an $R$-homomorphism $h \colon X' \to X$ such that $\varphi' = \varphi \circ h$. An $\mathsf{X}$-pre-cover $\varphi \colon X \to M$ is an \emph{$\mathsf{X}$-cover} if for the case $X' = X$ and $\varphi' = \varphi$, the equality $\varphi = \varphi \circ h$ can only be completed by automorphisms of $X$. Finally, an $\mathsf{X}$-pre-cover $\varphi \colon X \to M$ is \emph{special} if $\varphi$ is epic and ${\rm Ker}(\varphi) \in \mathsf{X}^{\perp_1}$. The concepts of (\emph{special}) (\emph{pre})\emph{envelopes} are dual. As well-known examples, we recall that every $R$-module $M$ has an injective envelope and a flat cover, which we denote by $M \rightarrowtail E(M)$ and $F(M) \twoheadrightarrow M$, respectively (here, the $R$-modules $E(M)$ and $F(M)$ are unique up to isomorphisms). See \cite{BEBE01,Tohoku} for details.

We mention $(\mathsf{P}(R),\Mod(R))$, $(\Mod(R),\mathsf{I}(R))$ and $(\mathsf{F}(R),[\mathsf{F}(R)]^{\perp_1})$ as examples of complete cotorsion pairs, where $\mathsf{P}(R)$, $\mathsf{I}(R)$ and $\mathsf{F}(R)$ denote the classes of projective, injective and flat $R$-modules, respectively. The corresponding projective, injective and flat dimensions of an $R$-module $M$ will be denoted by ${\rm pd}(M)$, ${\rm id}(M)$ and ${\rm fd}(M)$, respectively. 

On some occasions, we may consider orthogonal complements under torsion functors. If $\mathsf{M} \subseteq \Mod(R)$ and $\mathsf{C} \subseteq \Mod(R^{\rm op})$, their first Tor-orthogonal complements are defined as follows:
\begin{align*}
{}^{\top_1}\mathsf{M} & \coloneqq \{ Y \in \Mod(R^{\rm op}) \ \textrm{:} \ \Tor^R_1(Y,M) = 0 \text{ for every } M \in \mathsf{M} \}, \\
\mathsf{C}^{\top_1} & \coloneqq \{ X \in \Mod(R) \ \textrm{:} \ \Tor^R_1(C,X) = 0 \text{ for every } C \in \mathsf{C} \}.
\end{align*}


\subsection*{Duality pairs}

These pairs were introduced by Holm and J{\o}rgensen in \cite{HJ09}. Concretely, two classes $\mathsf{M} \subseteq \Mod(R^{\rm op})$ and $\mathsf{C} \subseteq \Mod(R)$ form a \emph{duality pair} $(\mathsf{M,C})$ \emph{over $R$} if:
\begin{enumerate}[(1)]
\item $M \in \mathsf{M}$ if, and only if, $M^+ \coloneqq \Hom_{\mathbb{Z}}(M,\mathbb{Q / Z}) \in \mathsf{C}$. 

\item $\mathsf{C}$ is closed under direct summands and finite coproducts. 
\end{enumerate}
One has a similar notion of duality pair in the case $\mathsf{M}$ is a class of $R$-modules, and $\mathsf{C}$ a class of $R^{\rm op}$-modules. In this case one says that $(\mathsf{M,C})$ is a duality pair over $R^{\rm op}$. A duality pair $(\mathsf{M,C})$ over $R$ is called:
\begin{enumerate}[(1)]
\setcounter{enumi}{2}
\item \emph{(co)product-closed} if $\mathsf{M}$ is closed under (co)products. 

\item \emph{perfect} if it is coproduct closed, $\mathsf{M}$ is closed under extensions and contains $R$ (regarded as an $R^{\rm op}$-module). 
\end{enumerate}
The previous types of duality pairs are important since they induce approximations by the classes $\mathsf{M}$ and $\mathsf{C}$. Indeed, it was proven in \cite[Thm. 3.1]{HJ09} that:
\begin{enumerate}[(i)]
\item If $(\mathsf{M,C})$ is coproduct closed, then $\mathsf{M}$ is covering.

\item If $(\mathsf{M,C})$ is product closed, then $\mathsf{M}$ is pre-enveloping.

\item If $(\mathsf{M,C})$ is perfect, then $(\mathsf{M},\mathsf{M}^{\perp_1})$ is a \emph{perfect cotorsion pair} (that is, a cotorsion pair such that $\mathsf{M}$ is covering and $\mathsf{M}^{\perp_1}$ is enveloping).
\end{enumerate}
Duality pairs were also studied by Bravo, Hovey and Gillespie in \cite{BGH14,GillespieDuality}. We point out \cite[Prop. 2.3]{GillespieDuality}, which asserts that the containments $\mathsf{P}(R^{\rm op}) \subseteq \mathsf{M}$ and $\mathsf{I}(R) \subseteq \mathsf{C}$ hold for every perfect duality pair $(\mathsf{M,C})$ over $R$. Furthermore, for such pairs the class $\mathsf{M}$ is closed under direct limits, and so $\mathsf{F}(R^{\rm op}) \subseteq \mathsf{M}$ by Lazard-Govorov's Theorem \cite[Thm. 4.34]{Lam99}. 

In \cite[Appx. A]{BGH14} and \cite[Def. 2.4]{GillespieDuality}, a duality pair $(\mathsf{M,C})$ over $R$ is called \emph{symmetric} if $(\mathsf{C,M})$ is a duality pair over $R^{\rm op}$. A \emph{complete} duality pair is a symmetric duality pair $(\mathsf{M,C})$ such that $(\mathsf{M,C})$ is a perfect duality pair. We can note from \cite[Lem. 1.2.11 (b) \& (d)]{GT} the following property of symmetric duality pairs with respect to Ext-orthogonal and Tor-orthogonal complements, where $\mathsf{FP}_2(R)$ denotes the class of finitely $2$--presented $R$-modules (see Section \ref{sec:wn-coh-her-reg} for a definition).

\begin{proposition}\label{ref:symmetric_FP2}
The containments ${}^{\perp_1}\mathsf{C} \subseteq \mathsf{M}^{\top_1}$ and $\mathsf{FP}_2(R) \cap \mathsf{M}^{\top_1} \subseteq {}^{\perp_1}\mathsf{C}$ hold for every symmetric duality pair $(\mathsf{M,C})$ over $R$.
\end{proposition}


\subsection*{Torsion pairs}

These pairs were first introduced by Dickson in the setting of abelian categories (see \cite{Dickson66}), but we shall follow the approach given by Stenstr\"om in \cite[\S. 2 of Ch. VI]{Stenstrom75}. Two classes $\mathsf{T,F} \subseteq \Mod(R)$ form a \emph{torsion pair} if 
\begin{align*}
\mathsf{T} & = \{ M \in \Mod(R) \ \text{:} \ \text{Hom}_R(M,F) = 0 \text{ for every } F \in \mathsf{F} \}, \\
\mathsf{F} & = \{ N \in \Mod(R) \ \text{:} \ \text{Hom}_R(T,N) = 0 \text{ for every } T \in \mathsf{T} \}.
\end{align*}
One usually refers to $\mathsf{T}$ as the \emph{torsion class}, and to $\mathsf{F}$ as the \emph{torsion--free class} of the pair $(\mathsf{T,F})$. By \cite[Prop. VI.2.1]{Stenstrom75}, $\mathsf{T}$ is a torsion class if, and only if, $\mathsf{T}$ is closed under quotients, coproducts and extensions. Dually, \cite[Prop. VI.2.2]{Stenstrom75} $\mathsf{F}$ is a torsion--free class if, and only if, $\mathsf{F}$ is closed under submodules, products and extensions. 

The standard example of a torsion pair $\mathbf{t} = (\mathsf{T,F})$ is the one given by the class $\mathsf{T}$ of torsion $R$-modules, and the class $\mathsf{F}$ of torsion--free $R$-modules, where $R$ is an integral domain. Recall that an $R$-module $M$ over such rings is called a \emph{torsion module} if for every $m\in M$ there exists a non-zero $r \in R$ such that $rm = 0$, and a \emph{torsion--free module} if $rm = 0$, with $r \in R$ and $m \in M$, implies that $r = 0$ or $m = 0$.


\subsection*{Tilting and cotilting modules and classes}

A class $\mathsf{T}$ of $R$-modules is called \emph{tilting} if 
\[
\mathsf{T} = \{ N \in \Mod(R) \, \text{:} \, \Ext^i_R(T,N) = 0 \, \text{for every} \, i \in \mathbb{Z}_{\geq 1} \},
\]
for some \emph{tilting module} $T \in \Mod(R)$, that is, $T$ satisfies the following conditions:
\begin{enumerate}[(1)]
\item ${\rm pd}(T) \leq 1$.

\item $\Ext^i_R(T,T^{(I)}) = 0$, for every $i \in \mathbb{Z}_{\geq 1}$ and every index set $I$, where $T^{(I)}$ denotes the coproduct of copies of $T$ indexed by $I$. 

\item There exist $r \in \mathbb{Z}_{\geq 0}$ and an exact complex $0 \to R \to T_0 \to T_1 \to \cdots \to T_r \to 0$ such that each $T_i$ is isomorphic to a direct summand of a coproduct of copies of $T$.
\end{enumerate}
\emph{Cotilting modules} and \emph{cotilting classes} are defined dually.


\section{Weakly $n$--coherent, weakly $n$--hereditary and weakly $n$--von Neumann regular rings}\label{sec:wn-coh-her-reg}

Given $n \in \mathbb{Z}_{\geq 0}$, recall that an $R$-module $M$ is \emph{finitely $n$--presented} (a.k.a. \emph{of type $\text{FP}_n$}) if it has a finite $n$--presentation, that is, an exact sequence 
\[
F_n \to F_{n-1} \to \cdots \to F_1 \to F_0 \to M \to 0
\]
where each $F_k$ is finitely generated and free. We shall denote this class of $R$-modules by $\mathsf{FP}_n(R)$. If $n = 0$ or $n = 1$, then $\mathsf{FP}_n(R)$ coincides with the class of finitely generated and finitely presented $R$-modules, respectively. We may also allow $n = \infty$ and set the intersection $$\mathsf{FP}_\infty(R) \coloneqq \bigcap_{n \in \mathbb{Z}_{\geq 0}} \mathsf{FP}_n(R),$$ which is known as the class of \emph{finitely $\infty$--presented} $R$-modules (a.k.a. \emph{super finitely presented} modules, or modules \emph{of type $\text{FP}_\infty$}). Moreover, note that $M \in \mathsf{FP}_\infty(R)$ if, and only if, there exists an exact complex 
\[
\cdots \to F_n \to F_{n-1} \to \cdots \to F_1 \to F_0 \to M \to 0
\]
where $F_n$ is finitely generated and free for every $n \in \mathbb{Z}_{\geq 0}$.


\subsection*{Weakly $\bm{n}$--coherent rings}

The class $\mathsf{FP}_n(R)$ is useful to propose and characterize generalizations of Noetherian and coherent rings, of  (semi--)hereditary rings, and of von Neumann regular rings. Let us recall how these rings are defined. 

Recall from \cite{Costa94} that a ring $R$ is \emph{left $n$--coherent} if $\mathsf{FP}_n(R) = \mathsf{FP}_{n+1}(R)$\footnote{The definition given by Costa in \cite{Costa94} is for commutative rings, but it can be perfectly stated for non-commutative rings as well.}. One can note that left $0$--coherent rings correspond to left Noetherian rings, while a ring is left $1$--coherent if, and only if, it is left coherent. Concerning these two classes of rings, it is well known that a ring is left Noetherian if, and only if, every left ideal is finitely generated. On the other hand, a ring is left coherent if, and only if, every finitely generated left ideal is finitely presented. A natural question is whether there exists a description of left $n$--coherent rings in terms of ideals. Specifically:

\begin{question}\label{q:ncoh}
Let $R$ be a ring in which every finitely ($n$-1)--presented left ideal is finitely $n$--presented. Is it true that $R$ is left $n$--coherent?
\end{question}

This question was posed by Dobbs, Kabbaj and Mahdou in \cite[p. 277]{DKM97}, and will be answered in the negative for the cases $n = 2,\, 3$ in Theorems \ref{thm:no-i-coh} and \ref{thm:debil2} below. Then, it makes sense to propose the following class of rings.

\begin{definition}\label{def:wncoh}
A ring $R$ is \textbf{left weakly $\bm{n}$--coherent} if every finitely ($n$-1)--presented ideal of $R$ is finitely $n$--presented. 
\end{definition}

The reader must be warned that weakly $n$--coherent rings are called $n$--coherent in \cite{DKM97}, while $n$--coherent rings in the sense of Costa are called \emph{strong} $n$--coherent in \cite{DKM97}.


\subsection*{Weakly $\bm{n}$--hereditary rings}

The class of left $n$--hereditary rings was introduced by Zhu in \cite{Zhu2012} and studied further in \cite{BravoParra}. Recall that a ring $R$ is \emph{left $n$--hereditary} if every finitely ($n$-1)--presented submodule of a projective left $R$-module is projective. These rings generalize left hereditary and left semi--hereditary rings, in the sense that a ring is left hereditary (resp., left semi--hereditary) if, and only if, it is left $0$--hereditary (resp., left $1$--hereditary)\footnote{For $n = 0$, the condition of being finitely ($-1$)--presented is trivial, that is, any left $R$-module is finitely ($-1$)--presented.}. It is well known that a ring $R$ is left (semi--)hereditary if, and only if, every (finitely generated) left ideal of $R$ is projective. As in the case of left weakly $n$--coherent rings, the following question arises naturally:

\begin{question}\label{q:nher}
Let $R$ be a ring in which every finitely ($n$-1)--presented left ideal is projective. Is it true that $R$ is left $n$--hereditary?
\end{question}

This question was posed by Bravo and the first named author in \cite[Q. 3.7]{BravoParra}, and a negative answer is provided in Theorems \ref{thm:no-i-coh} and \ref{thm:debil2} below. Thus, the following definition makes sense.

\begin{definition}\label{def:wnher}
A ring $R$ is \textbf{left weakly $\bm{n}$--hereditary} if every finitely ($n$-1)--presented ideal of $R$ is projective. 
\end{definition}


\subsection*{Weakly $\bm{n}$--von Neumann regular rings}

The class of \emph{left $n$--regular rings} was introduced by Zhu in \cite{Zhu2012}. These are defined as those rings $R$ over which every finitely $n$--presented left $R$-module is projective. If $n = 1$, then left $1$--regular rings are precisely the von Neumann regular rings\footnote{Recall that the definition of von Neumann regular ring is left-right symmetric.}. Moreover, recall that $R$ is von Neumann regular if, and only if, every finitely generated left ideal of $R$ is a direct summand of $R$. For $n > 0$, we propose the following class of rings:

\begin{definition}\label{def:wnher}
A ring $R$ is \textbf{left weakly $\bm{n}$--von Neumann regular} if every finitely ($n$-1)--presented ideal of $R$ is a direct summand of $R$. 
\end{definition}

For simplicity, from now on left weakly $n$--von Neumann regular rings will be called \emph{left weakly $n$--regular}. As one may expect, we have the following question:

\begin{question}\label{q:nreg}
Let $R$ be a left weakly $n$--regular ring. Is it true that $R$ is left $n$--regular?
\end{question}

From now on, left (weakly) $n$--coherent rings will be simply called (weakly) $n$--coherent, and by right (weakly) $n$--coherent rings we mean rings $R$ such that $R^{\rm op}$ is (weakly) $n$--coherent. We adopt the same convention for $n$--hereditary and $n$--regular rings, and their weak counterparts. Characterizations of these classes of rings will be provided later in Section \ref{sec:characterizations}.


\section{Examples of weakly $n$--coherent rings that are not $n$--coherent}\label{sec:counter} 

In this section, we construct examples of commutative weakly $n$--coherent rings which are not $n$--coherent, for the cases $n = 2,\,3$. We point out that our examples also represent instances of weakly $n$--hereditary (resp., weakly $n$--regular) rings which are not $n$--hereditary (resp., $n$--regular), thus answering Questions \ref{q:ncoh}, \ref{q:nher} and \ref{q:nreg} in the negative.


\subsection*{Settings}

Consider the finite field $\mathbb{F}_2 = \{ 0, 1 \}$ of integers modulo $2$, along with the commutative polynomial ring in countably many variables $x_k$, where $k \in \mathbb{Z}_{\geq 0}$, and coefficients in $\mathbb{F}_2$. For notation purposes, this ring will be written as 
\[
S_2 \coloneqq \mathbb{F}_2[x_1, x_2, \dots] \hspace{0,3 cm} \text{or} \hspace{0,3 cm} S_3 \coloneqq \mathbb{F}_2[x_0,x_1, x_2, \dots].
\]
In what follows, the idea is to choose a suitable ideal $J_n$ of $S_n$ so that $S_n / J_n$ is weakly $n$--coherent but not $n$--coherent, for $n = 2,\,3$. The most important feature of 
\[
R_n \coloneqq S_n/J_n
\] 
will be that every finitely $(n\mbox{-}1)$--presented ideal of $R_n$ is $0$ or $R_n$ itself. Now, let $J_n$ be the ideal of $S_n$ generated by the polynomials according to the following settings:

\begin{setting}[$n = 2$]\label{setting2}
The generating set for the ideal $J_2$:
\begin{enumerate}[(1)]
\item $x_1\, x_2$.

\item $x_i \, x_j$, for each $i, j \in \mathbb{Z}_{\geq 3}$;

\item $x_1\, x_{3s+1}$, for each $s\in \mathbb{Z}_{\geq 0}$;

\item $x_2 \, x_{3s+2}$, for each $s\in \mathbb{Z}_{\geq 0}$;

\item $x_1 \, x_{3s} + x_2 \, x_{3s}$, for each $s \in \mathbb{Z}_{\geq 1}$. 
\end{enumerate}
\end{setting}

\begin{setting}[$n = 3$]\label{setting3}
The generating set for the ideal $J_3$:
\begin{enumerate}[(1)]
\item $x_0 \, x_0$ and $x_0 \, x_5$;

\item $x_i \, x_{i+1}$, for $i = 0,1$;

\item $x_i \, x_j$, for each $i, j \in \mathbb{Z}_{\geq 3}$;

\item $x_1 \, x_{3s+1}$, for each $s \in \mathbb{Z}_{\geq 0}$;

\item $x_2 \, x_{3s+2}$, for each $s \in \mathbb{Z}_{\geq 0}$;

\item $x_1 \, x_{3s} + x_2 \, x_{3s}$, for each $s \in \mathbb{Z}_{\geq 1}$; 

\item $x_0 \, x_{3s} + x_1 \, x_{3s}$, for each $s \in \mathbb{Z}_{\geq 1}$;

\item $x_0 \, x_{3s+1} + x_2 \, x_{3s+1}$, for each $s \in \mathbb{Z}_{\geq 1}$; 

\item $x_0 \, x_{3s+2} + x_1 \, x_{3s+2}$, for each $s \in \mathbb{Z}_{\geq 2}$. 

\item $x_0 \, x_2 + x_1 \, x_5$. 
\end{enumerate}
\end{setting}

\begin{notation}
Consider the quotient ring $R_n \coloneqq S_n / J_n$ for each $n \in \{2, 3\}$. Elements in $S_n$ and $R_n$ will be denoted by 
\[
p \in S_n \text{ \ and \ } \overline{p} \in R_n,
\] 
respectively. 
\end{notation}


\subsection*{Technical lemmas}

In what follows, $S^\ast_n$ will denote the set of polynomials in $S_n$ with null constant term, that is, $S^\ast_n \coloneqq {\rm Ker}({\rm ev}_{\vec{0}})$ where ${\rm ev}_{\vec{0}} \colon S_n \to \mathbb{F}_2$ is the evaluation at $0$. Thus, $p \in S^\ast_n$ if, and only if, $p(\vec{0}) = 0$, where $\vec{0}$ is the null vector of the $\mathbb{F}_2$-vector space $\mathbb{F}_2^{(\mathbb{Z}_{\geq 3-n})}$ (the coproduct of copies of $\mathbb{F}_2$ indexed by $\mathbb{Z}_{\geq 3-n}$). Note that $S^\ast_n$ is a maximal ideal of $S_n$, since it is the kernel of the ring epimorphism ${\rm ev}_0$, and $S_n / S^\ast_n \simeq \mathbb{F}_2$ is a field. 

\begin{lemma}\label{lem:five-properties}
The following assertions hold for each $n \in \{2,3\}$:
\begin{enumerate}[(1)]
\item The product of any three variables $x_\alpha$, $x_\beta$ and $x_\gamma$ in $S_n$ is in $J_n$;

\item For every $p \in S_n$, there exists a unique $p^\ast \in S^\ast_n$ and a unique $a_p \in \mathbb{F}_2$ such that 
\[
p = p^\ast + a_p.
\]

\item $p^2 \in J_n$, whenever $p \in S_n^{\ast}$;

\item If $p \in S_n$ and $a_p = 1$, then $\overline{p}$ is a unit of $R_n$;

\item If $\mathsf{Ann}_{R_n}(\overline{p}) \neq 0$, then $p \in S_n^{\ast}$. 
\end{enumerate}
\end{lemma}

\begin{proof} 
Note that part (2) is clear, while part (5) follows from (4). So we only focus on showing (1), (3) and (4).
\begin{enumerate}[(1)]
\item We only need to check this assertion for $n = 3$. If we let $x_\alpha, x_\beta, x_\gamma \in S_3$, we may assume without loss of generality that $0 \leq \alpha < \beta < \gamma$, since $x_t^2 \in J_3$, for all $t \in \mathbb{Z}_{\geq 0}$. Now, we consider the following cases: 
\begin{enumerate}[(i)]
\item[(i)] If $\alpha = 2$, then $x_\beta \, x_\gamma \in J_3$ by Setting \ref{setting3}--(3).

\item[(ii)] If $\alpha = 1$, then we have two possible subcases: 
\begin{enumerate}
\item[(ii)-(a)] if $\beta = 2$, then $x_\alpha \, x_\beta = x_1 \, x_2 \in J_3$ by Setting \ref{setting3}--(2); or

\item[(ii)-(b)] if $\beta > 2$, then $\beta, \gamma \in \mathbb{Z}_{\geq 3}$ and thus $x_\beta \, x_\gamma \in J_3$ by Setting \ref{setting3}--(3). 
\end{enumerate}

\item[(iii)] If $\alpha = 0$, then we have five possible subcases: 
\begin{enumerate}
\item[(iii)-(a)] If $\beta = 1$, then $x_\alpha \, x_\beta = x_0 \, x_1 \in J_3$ by Setting \ref{setting3}--(2).

\item[(iii)-(b)] If $\beta = 2$ and $\gamma = 3s$ for some $s \in \mathbb{Z}_{\geq 1}$, then 
\begin{align*}
x_\beta \, x_\gamma & = x_2 \, x_{3s} = (x_2 \, x_{3s} + x_1 \, x_{3s}) - x_1 \, x_{3s}, \\
x_\alpha \, x_\beta \, x_\gamma & = x_0 \, (x_1 \, x_{3s} + x_2 \, x_{3s}) - x_0 \, x_1 \, x_{3s},
\end{align*}
where $x_1 \, x_{3s} + x_2 \, x_{3s} \in J_3$ by Setting \ref{setting3}--(6) and $x_0 \, x_1 \in J_3$ by Setting \ref{setting3}--(2). Then, $x_\alpha \, x_\beta \, x_\gamma \in J_3$. 

\item[(iii)-(c)] If $\beta = 2$ and $\gamma = 3s+1$ for some $s \in \mathbb{Z}_{\geq 1}$, then 
\begin{align*}
x_\beta \, x_\gamma & = x_2 \, x_{3s+1} = (x_0 \, x_{3s+1} + x_2 \, x_{3s+1}) - x_0 \, x_{3s+1}, \\
x_\alpha \, x_\beta \, x_\gamma & = x_0 \, (x_0 \, x_{3s+1} + x_2 \, x_{3s+1}) - x^2_0 \, x_{3s+1},
\end{align*}
where $x_0 \, x_{3s+1} + x_2 \, x_{3s+1} \in J_3$ by Setting \ref{setting3}--(8) and $x^2_0 \in J_3$ by Setting \ref{setting3}--(1). Then, $x_\alpha \, x_\beta \, x_\gamma \in J_3$. 

\item[(iii)-(d)] If $\beta = 2$ and $\gamma = 3s+2$ for some $s \in \mathbb{Z}_{\geq 1}$, then $x_\alpha \, x_\beta \, x_\gamma \in J_3$ by Setting \ref{setting3}--(5). 

\item[(iii)-(e)] If $\beta \geq 3$, then $x_\alpha \, x_\beta \, x_\gamma \in J_3$ by Setting \ref{setting3}--(3).
\end{enumerate}
\end{enumerate}

\item[(3)] Follows by part (1), the fact that $x^2_t \in J_n$ for every $t \in \mathbb{Z}_{\geq 0}$, and that $\mathbb{F}_2$ is a field of characteristic $2$. 

\item[(4)] Let $p \in S_n$ such that $a_p = 1$, and consider the unique decomposition $p = p^\ast + 1$ from part (2). We have that: 
\begin{align*}
p^2 = & (p^\ast + 1) \, (p^{\ast} + 1) = (p^{\ast})^2 + p^\ast + p^\ast + 1 = (p^{\ast})^2+1.
\end{align*}
From item (3), we obtain that $(p^{\ast})^2 \in J_n$, and so $\overline{p}^2 = \overline{1}$. Thus, $\overline{p}$ is a unit of $R_n = S_n / J_n$. 
\end{enumerate} 
\end{proof}

In the next lemma, consider for every $j \in \mathbb{Z}_{\geq 1}$ the set
\[
[j] \coloneqq \{ 1, 2, \dots, j \},
\] 
and let
\[
D_j^{n} \coloneqq \{ f \colon [j] \to \mathbb{Z}_{\geq 3-n} \ \text{ : } \ \text{$f$ is a monotonic non-decreasing function} \}
\]
for each $n \in \{2, 3\}$.

\begin{lemma}\label{fact2}
For every $p^\ast \in S^\ast_n\setminus\{0\}$, there exists a unique $m \in \mathbb{Z}_{\geq 1}$ and a unique decomposition 
\[
p^\ast = p^{\ast,1} + p^{\ast,2} + \cdots + p^{\ast,m}
\]
such that
\[
p^{\ast,j} = \sum_{ f \in F_j } x_{f(1)} \, x_{f(2)} \cdots x_{f(j-1)} \, x_{f(j)}
\] 
where $F_j$ is a finite subset of $D_j^{n}$, and $F_m \neq \emptyset$. In this case, we say that $m$ is the degree of $p^\ast$, denoted by $m = {\rm deg}(p^\ast)$. In particular, if $F_j = \emptyset$, then $p^{\ast,j} = 0$. 
\end{lemma}

\begin{lemma}\label{fact4}
Keeping the notation of the previous lemma, the following assertions hold true for each $n \in \{ 2, 3 \}$:
\begin{enumerate}[(1)]
\item $J_n \subseteq S^\ast_n$.

\item If $p \in J_n$, then $p^{\ast,1} = 0$.
\end{enumerate}
\end{lemma}

\begin{proof}
For part (1), it suffices to note that every generator of $J_n$ belongs to $S^\ast_n$, since $S^\ast_n$ is an ideal of $S_n$. Regarding part (2), let $0 \neq p \in J_n$. By Lemma \ref{fact2} and part (1), we have that $p = p^{\ast,1} + p^{\ast,2} + \cdots + p^{\ast,m}$, assuming that $m = {\rm deg}(p)$. On the other hand, since $0 \neq p \in J_n$ and $J_n$ is generated by homogeneous polynomials of degree 2, we deduce that $m \geq 2$ and each monomial of $p$ has degree at least 2. Hence, $p^{\ast,1} = 0$.
\end{proof}

\begin{lemma}\label{lema4}
Given $m \in \mathbb{Z}_{\geq 3-n}$, if $p_1, p_2, \dots, p_t \in S_n^\ast$ and $s_1, s_2, \dots, s_t \in S_n$ are polynomials such that 
\[
x_m + \sum^t_{j = 1} s_j \, p_j \in J_n,
\]
then there exists some $j \in [t]$ such that ${\rm ev}_{\vec{e_m}}(x_m + p^{\ast,1}_j) = 0$, where $\vec{e_m} = (e^k_m)_{k \in \mathbb{Z}_{\geq 3-n}}$ is the vector in $\mathbb{F}_2^{(\mathbb{Z}_{\geq 3-n})}$ given by 
\[
e^k_m = \delta_{km} = \left\{ \begin{array}{ll} 1 & \text{if } k = m, \\ 0 & \text{otherwise}, \end{array} \right.
\]
and such that $\overline{s_j}$ is a unit in $R_n$.
\end{lemma}

\begin{proof}
Denote $q = x_m + \sum^t_{j = 1} s_j \, p_j $. By Lemma \ref{lem:five-properties} (2), $S^\ast_n \ni p_j = p^\ast_j$ and $s_j = s^\ast_j + a_j$, with $s^\ast_j \in S^\ast_n$ and $a_j \in \mathbb{F}_2$, for every $j \in [t]$. Then, 
\[
q = x_m + \sum^t_{j = 1} s_j \, p_j = x_m + \sum^t_{j = 1} (s^\ast_j + a_j) \, p^\ast_j = x_m + \sum^t_{j = 1} a_j \, p^\ast_j + \sum^t_{j = 1} s^\ast_j\, p^\ast_j.
\]
Since $q \in J_n$, by Lemma \ref{fact4} (2) we have that $q^{\ast,1} = 0$. On the other hand, note that each monomial of $s^\ast_j\, p^\ast_j$ has degree at least $2$, and so
\[
0 = q^{\ast,1} = x_m + \sum^t_{j = 1} a_j \, p^{\ast,1}_j.
\]
Thus, there exists $j_0\in [t]$ such that $a_{j_0} = 1$ (and so, $\overline{s_{j_0}}$ is a unit in $R_n$, by Lemma \ref{lem:five-properties} (4)). Then, letting $\mathcal{J} \coloneqq \{ j \in [t] \, \text{:} \, a_j = 1 \}$, we can rewrite the previous equality as:
\[
0 = q^{\ast,1} = x_m + \sum_{j \in \mathcal{J}} \, p^{\ast,1}_j.
\]
Applying ${\rm ev}_{\vec{e_m}}$ yields 
\[
0 = 1 + \sum_{j \in \mathcal{J}} p^{\ast,1}_j(\vec{e_m}).
\] 
Therefore, there exists $j \in \mathcal{J}$ such that $p^{\ast,1}_j(\vec{e_m}) = 1$. 
\end{proof}

The following notation and lemma apply to any ring $R$ (not necessarily the rings $S_n$ and $R_n$ considered so far).

\begin{notation}
For each finitely generated left $R$-module $M$, set 
\[
\mu(M) \coloneqq \min\{ n \in \mathbb{Z}_{\geq 1} \, \text{:} \, \text{there exists an epimorphism} \, R^{n} \twoheadrightarrow M \}.
\] 
In particular, we can always consider an epimorphism of the form $\rho_M \colon R^{\mu(M)}\twoheadrightarrow M$. 	
\end{notation}

\begin{lemma}\label{lem: mini}
Let $M$ be a non-zero finitely generated left $R$-module, and consider an epimorphism $\rho_M \colon R^{\mu(M)}\twoheadrightarrow M$. Then, the image $\operatorname{Im}(\pi_j \, \iota)$ contains no units of $R$ for every integer $j \in [\mu(M)]$, where $\iota \colon \operatorname{Ker}(\rho_M) \hookrightarrow R^{\mu(M)}$ denotes the canonical inclusion and $\pi_j \colon R^{\mu(M)}\twoheadrightarrow R$ denotes the $j$-th canonical projection.
\end{lemma}

\begin{proof}
The case $\mu(M)=1$ is clear. So we may assume that $\mu(M) > 1$. Now suppose instead that there exists $j \in [\mu(M)]$ such that $\operatorname{Im}(\pi_j \, \iota) = R$. Then, we have the following commutative diagram in Mod($R$): 
\[
\begin{tikzpicture}[description/.style={fill=white,inner sep=2pt}] 
\matrix (m) [matrix of math nodes, row sep=2.3em, column sep=2.3em, text height=1.25ex, text depth=0.25ex] 
{ 
{} & 0 & 0 \\
0 & \operatorname{Ker}(\pi_j \, \iota) & R^{\mu(M)-1} & C & 0 \\
0 & \operatorname{Ker}(\rho_M) & R^{\mu(M)} & M & 0 \\
{} & \operatorname{Im}(\pi_j \, \iota) & R \\
{} & 0 & 0 \\
}; 
\path[->]
(m-2-1) edge (m-2-2) (m-2-2) edge (m-2-3) (m-2-3) edge (m-2-4) (m-2-4) edge (m-2-5)
(m-3-1) edge (m-3-2) (m-3-2) edge node[above] {\footnotesize$\iota$} (m-3-3) (m-3-3) edge node[above] {\footnotesize$\rho_M$} (m-3-4) (m-3-4) edge (m-3-5)
(m-1-2) edge (m-2-2) (m-1-3) edge (m-2-3)
(m-2-2) edge (m-3-2) (m-2-3) edge (m-3-3) 
(m-3-2) edge node[left] {\footnotesize$\pi_j \, \iota$} (m-4-2) (m-3-3) edge node[right] {\footnotesize$\pi_j$} (m-4-3)
(m-4-2) edge (m-5-2) (m-4-3) edge (m-5-3)
;
\path[dashed,->]
(m-2-4) edge node[right] {\footnotesize$\sim$} (m-3-4)
;
\path[-,font=\scriptsize]
(m-4-2) edge [double, thick, double distance=2pt] (m-4-3)
;
\end{tikzpicture}
\]  
where the dotted $R$-homomorphism is given by the universal property of cokernels. Note from the Snake lemma that this $R$-homomorphism is actually an isomorphism, contradicting the minimality of $\mu(M)$. 
\end{proof}

Now we go back to our study of the quotient rings $R_n$. In what follows, given a ring $R$ and a finite coproduct $R^m$ of $m$ copies of $R$, with $m$ a positive integer, by $e_j$ we denote the element in $R^m$ such that $\pi_i(e_j) = 1_R$ if $i = j$, and $0_R$ otherwise.

\begin{lemma}\label{lem:key} 
Let $R$ be either $R_2$ or $R_3$. Suppose $N$ is a finitely presented submodule of a finitely generated and free $R$-module $R^{m}$ (where $m \in \mathbb{Z}_{\geq 1}$), and consider the exact sequence in ${\rm Mod}(R)$ of the form
\[
R^{\mu(\operatorname{Ker}(\rho_N))} \xrightarrow{\iota' \, \rho_{ \operatorname{Ker}(\rho_N)}} R^{\mu(N)} \xrightarrow{\iota \, \rho_N} R^m
\]
where $\iota \colon N\hookrightarrow R^{m}$ and $\iota' \colon \operatorname{Ker}(\rho_N) \hookrightarrow R^{\mu(N)}$ denote the respective inclusions. 

If $\overline{x_k} \, e_j\in \operatorname{Ker}(\rho_N)$ for some $\overline{x_k}\in R$ and $j \in [\mu(N)]$, then there exists an epimorphism $\pi \colon R^{\mu(\operatorname{Ker}(\rho_N))} \twoheadrightarrow \operatorname{Ker}(\rho_N)$ such that $\pi(e_1) = \overline{x_k} \, e_j$. 
\end{lemma}

\begin{proof}
For simplicity, we put 
\[
r \coloneqq \mu(\operatorname{Ker}(\rho_N)), \, \, t \coloneqq \mu(N) \, \, \text{and} \, \, f \coloneqq \iota' \, \rho_{ \operatorname{Ker}(\rho_N)}.
\] 
Furthermore, we denote
\[
f(e_{\alpha}) \coloneqq (\overline{p_{(\alpha,1)}},\overline{p_{(\alpha,2)}},\dots,\overline{p_{(\alpha,t)}}), \, \, \text{for all $\alpha \in [r]$}.
\] 
By Lemma \ref{lem: mini}, we can note that each $\overline{p_{(\alpha,\beta)}} = \pi_\beta \, f(e_\alpha) \in {\rm Im}(\pi_\beta \, \iota')$ is not a unit in $R$. Then, Lemma \ref{lem:five-properties} (4) implies that each $p_{(\alpha,\beta)}$ is in $S_n^\ast$. Now, by assumption, we can take $(\overline{a_1},\overline{a_2},\dots,\overline{a_r})\in R^{\mu(\operatorname{Ker}(\rho_N))}$ such that $\overline{x_k} \,  e_j = f(\overline{a_1},\overline{a_2},\dots,\overline{a_r})$. Thus, we get 
\begin{align}\label{eqn1}
\overline{x_k} \, e_j & = \sum_{\alpha=1}^r f(\overline{a_\alpha} \, e_\alpha) = \sum_{\alpha=1}^r \overline{a_\alpha} \, f( e_\alpha) = \sum_{\alpha=1}^r \overline{a_\alpha} \, (\overline{p_{(\alpha,1)}},\overline{p_{(\alpha,2)}}, \dots, \overline{p_{(\alpha,t)}}).
\end{align}
From the previous equality, we deduce that 
\[
\overline{x_k} = \overline{a_1} \, \overline{p_{(1,j)}} + \cdots + \overline{a_r} \, \overline{p_{(r,j)}},
\] 
that is, 
\[
x_k + a_1 \, p_{(1,j)} + \cdots + a_r \, p_{(r,j)} \in J_n,
\] 
where $n \in \{2, 3\}$. By Lemma \ref{lema4}, there is $\alpha \in \{1, \dots, r\}$ such that $\overline{a_{\alpha}}$ is a unit of $R$. Solving for $f(e_\alpha)$ in the equation \eqref{eqn1} yields 
\[
\operatorname{Ker}(\rho_N) = R\,\overline{x_k} \, e_j + \sum_{\beta\neq \alpha} R\,f(e_\beta).
\]
Now, the construction of $\pi$ follows immediately.    
\end{proof}


\subsection*{Weakly $\bm{n}$--coherent rings which are not $\bm{n}$--coherent (cases $\bm{n = 2, \, 3}$)}

In this subsection we show that $R_2$ is a weakly $2$--coherent ring which is not $2$--coherent, and that $R_3$ is a weakly $3$--coherent ring which is not $3$--coherent.

\begin{theorem}\label{thm:no-i-coh}
The following assertions hold:
\begin{enumerate}[(1)]
\item $R_2$ is not a 2--coherent ring.

\item $R_3$ is not a 3--coherent ring. \\
\end{enumerate}
\end{theorem}

\begin{proof} ~\
\begin{enumerate}
\item Consider the $R_2$-homomorphism $f \colon R_2 \to R_2 \times R_2$ given by 
\[
f(\overline{s}) = (\overline{s} \, \overline{x_1}, \overline{s} \, \overline{x_2}).
\] 
The idea is to show that ${\rm CoKer}(f)$ is finitely $2$--presented but not finitely $3$--presented. We split our proof into several parts:
\begin{itemize}
\item \underline{Description of ${\rm Ker}(f)$}: Let $\overline{s} \in \operatorname{Ker}(f)$ and note that $\mathsf{Ann}_{R_2}(\overline{s}) \neq 0$. It follows from Lemma \ref{lem:five-properties} (5) that $s \in S_2^{\ast}$, and so by Lemma \ref{lem:five-properties} (1) we obtain that $s^{\ast,1} \, x_1$ and $s^{\ast,1} \, x_2$ are in $J_2$. Using this, one can show that each monomial $x_j$ of $s^{\ast,1}$ satisfies that $x_j \, x_1, x_j \, x_2 \in J_2$, and hence $s^{\ast,1}$ is of the form $s^{\ast,1} = \lambda_1 \, x_1 + \lambda_2 \, x_2$, with $\lambda_1, \lambda_2 \in \mathbb{F}_2$. On the other hand, note that $\overline{p^{\ast,2}} \in R_2 \, \overline{x_1} + R_2 \, \overline{x_2}$, for all $p \in S_2^{\ast}$ (see Setting \ref{setting2} above). This implies that $\overline{s} = \overline{s^{\ast,1} + s^{\ast,2}} = \overline{s^{\ast,1}} + \overline{s^{\ast,2}} \in R_2\overline{x_1} + R_2\overline{x_2}$, by Lemma \ref{lem:five-properties} (1) along with (1), (3), (4) in Setting \ref{setting2}. Thus, we deduce that
\[
\operatorname{Ker}(f) = R_2 \, \overline{x_1} + R_2 \, \overline{x_2},
\]
and in particular, $\operatorname{Ker}(f)$ is finitely generated, and so ${\rm CoKer}(f)$ is finitely $2$--presented.

\item \underline{$\operatorname{Ker}(f)$ is not finitely presented}: Let $g \colon R_2\times R_2 \twoheadrightarrow \operatorname{Ker}(f)$ be the epimorphism given by 
\[
g(\overline{s_1},\overline{s_2}) = \overline{s_1} \, \overline{x_1} + \overline{s_2} \, \overline{x_2},
\] 
and suppose that $\operatorname{Ker}(g)$ is finitely generated. This induces an exact sequence of the form
\[
R_2^{\mu(\operatorname{Ker}(g))} \xrightarrow{\iota' \, \rho_{\operatorname{Ker}(g)}} R_2^{2} \xrightarrow{\iota \, g} R_2,
\]
where $\iota \colon \operatorname{Ker}(f) \hookrightarrow R_2$ and $\iota' \colon \operatorname{Ker}(g) \hookrightarrow R_2^2$ denote the corresponding inclusions. Now for each $\alpha \in [\mu(\operatorname{Ker}(g))]$, we set
\[
(\iota' \, \rho_{\operatorname{Ker}(g)})(e_{\alpha}) \coloneqq (\overline{p_\alpha},\overline{q_\alpha}),
\] 
for some $p_\alpha,q_\alpha \in S_2^{\ast}$ by Lemmas \ref{lem: mini} and \ref{lem:five-properties} (4). Thus, there exists a finite subset $\Omega \subseteq \mathbb{Z}_{\geq 1}$ such that $p_{\alpha},q_{\alpha} \in (x_\omega \colon \omega\in \Omega)$ (the ideal of $S_2$ generated by the variables $x_\omega$), for each $\alpha$. We choose a variable $x_\beta \in S_2$ such that $x_\beta \notin (x_\omega \colon \omega\in \Omega)$ and $x_\beta \, x_1\in J_2$ (see (3) in Setting \ref{setting2}). Note that $g((\overline{x_\beta},0))  = \overline{x_\beta} \, \overline{x_1} = \overline{0}$. This implies that 
\begin{align*}
\hspace{2cm} (\overline{x_\beta},0) & = \overline{s_1} \, (\overline{p_1},\overline{q_1}) + \cdots + \overline{s_{\mu(\operatorname{Ker}(g))}} \, (\overline{p_{\mu(\operatorname{Ker}(g))}},\overline{q_{\mu(\operatorname{Ker}(g))}})
\end{align*}
for some $s_1, \dots, s_{\mu(\operatorname{Ker}(g))} \in S_2$. Applying Lemma \ref{lema4}, we get that there exists $\alpha \in [\mu(\operatorname{Ker}(g))]$ such that $p_\alpha^{\ast,1}(\vec{e_\beta})=1$. This shows that $x_\beta \in (x_\omega \colon \omega\in \Omega)$, which is a contradiction. \\
\end{itemize}
	
\item Consider the $R_3$-homomorphism $f \colon R_3\longrightarrow R_3^3$ given by 
\[
f(\overline{s}) = (\overline{s} \, \overline{x_0}, \overline{s} \, \overline{x_1}, \overline{s} \, \overline{x_5}).
\] 
The idea is to show that ${\rm CoKer}(f)$ is finitely $3$--presented but not finitely $4$--presented. As in (1), we split our proof into several parts:
\begin{itemize}
\item \underline{Description of $\operatorname{Ker}(f)$}: Let $\overline{s} \in \operatorname{Ker}(f)$. Note that $s \in S_3^{\ast}$, and so $s^{\ast,1} \, x_0, s^{\ast,1} \, x_1, s^{\ast,1} \, x_5 \in J_3$ by Lemma \ref{lem:five-properties} (1). Using the first relation $s^{\ast,1} \, x_0\in J_3$, by an argument similar to the previous case (1), we can deduce that each monomial $x_a$ of $s^{\ast,1}$ satisfies $x_a \, x_0 \in J_3$. It follows that 
\[
s^{\ast,1} = \lambda_1 \, x_0 + \lambda_2 \, x_1 + \lambda_3 \, x_5,
\] 
for some $\lambda_1,\lambda_2, \lambda_3 \in \mathbb{F}_2$ (see Setting \ref{setting3}). Since $x_1 \, x_5\notin J_3$, we can note that 
\[
s^{\ast,1} = \lambda_1 \, x_0.
\] 
On the other hand, from Setting \ref{setting3} again, we deduce that $\overline{p^{\ast,2}} \in R_3\,\overline{x_0}$, for all $p \in S_3^\ast$. Combining this with the previous facts associated to $s$ yields the following equality:   
\[
\operatorname{Ker}(f) = R_3\,\overline{x_0}.
\]

\item \underline{$\operatorname{Ker}(f)$ is finitely presented but not finitely $2$--presented}: Consider the epimorphism $g \colon R_3 \twoheadrightarrow R_3\overline{x_0}$ given by
\[
g(\overline{s}) = \overline{s} \, \overline{x_0}.
\] 
In this case, we get $\operatorname{Ker}(g) = R_3 \, \overline{x_0} + R_3 \, \overline{x_1} + R_3 \, \overline{x_5}$ and, since there exist infinitely many variables $x_\beta$ such that $x_\beta \, x_1\in J_3$, by an argument similar to the previous case, we deduce that $\operatorname{Ker}(g)$ is not finitely presented.
\end{itemize}
\end{enumerate}
\end{proof}

\mbox{}

\begin{theorem}\label{thm:debil2}
The following assertions hold:
\begin{enumerate}[(1)]
\item The only finitely presented ideals of $R_2$ are $0$ and $R_2$ itself. In particular, $R_2$ is a weakly $2$--coherent ring.

\item The only finitely $2$--presented ideals of $R_3$ are $0$ and $R_3$ itself. In particular, $R_3$ is a weakly $3$--coherent ring. \\
\end{enumerate}
\end{theorem}

\begin{proof} ~\
\begin{enumerate}[(1)]
\item Let $I$ be a non-zero finitely presented ideal of $R_2$, and consider an epimorphism $\rho_I \colon R_2^{n} \twoheadrightarrow I$, where $n \coloneqq \mu(I)$. Notice that $\rho_I(e_{\alpha}) = \overline{q_{\alpha}}$ is a unit of $R_2$, and hence $I = R_2$, whenever $q_\alpha \notin S_2^{\ast}$ (see Lemma \ref{lem:five-properties} (4)). The proof reduces to obtaining a contradiction assuming that  $q_\alpha\in S_2^{\ast}$ for every $1 \leq \alpha \leq n$. For $\alpha = 1$ we analyze four possible cases according to the following decompositions of $q_1^{\ast,1}$ in terms of $x_1$, $x_2$ and some homogeneous polynomial $p \in \mathbb{F}_2[x_3,x_4,\dots]$ of degree $1$ (the other cases $\alpha \neq 1$ follow in a similar way):
\begin{enumerate}[(1)]
\item[$\bullet$] \underline{Case 1}: $q_1^{\ast,1} = x_1 + p$;

\item[$\bullet$] \underline{Case 2}: $q_1^{\ast,1} = x_2+p$;

\item[$\bullet$] \underline{Case 3}: $q_1^{\ast,1} = x_1+x_2+p$;

\item[$\bullet$] \underline{Case 4}: $q_1^{\ast,1} = p$.
\end{enumerate}
Using (3), (4), (5) and (2) in Setting \ref{setting2} in Cases 1, 2, 3 and 4, respectively, we deduce that there are infinitely many $x_\delta \in S_2$ such that $\overline{x_\delta} \, \overline{q_1} = \overline{0}$, since  $\overline{x_\delta} \, \overline{q_1^{\ast,j}} = \overline{0}$ for each $j \geq 2$, by Lemma \ref{lem:five-properties} (1). On the other hand, from the fact that $\operatorname{Ker}(\rho_I)$ is finitely generated, we can consider an epimorphism 
\[
f \coloneqq \rho_{\operatorname{Ker}(\rho_I)} \colon R_2^t \twoheadrightarrow \operatorname{Ker}(\rho_I),
\] 
where $t = \mu(\operatorname{Ker}(\rho_I))$. For every $\beta \in [t]$, let us use the notation
\[
f(e_\beta) = (\overline{\psi_{(\beta,1)}}, \dots, \overline{\psi_{(\beta,n)}}).
\]
From Lemmas \ref{lem: mini} and \ref{lem:five-properties} (4), we get that $\psi_{(\beta,j)} \in S_2^{\ast}$, for every $j \in [n]$. Thus, there exists a finite subset $\Omega \subseteq \mathbb{Z}_{\geq 1}$ such that $\psi_{(\beta,j)} \in (x_\omega \colon \omega\in \Omega)$ (the ideal of $S_2$ generated by the variables $x_\omega$), for all $\beta \in [t]$ and $j \in [n].$ Now, choose a variable $x_\delta \in S_2$ such that $x_{\delta} \notin (x_\omega \colon \omega\in \Omega)$ and $\overline{x_\delta} \, \overline{q_1} = \overline{0}$ (as explained in the cases above). Thus, $\overline{x_\delta} \, e_1 \in \operatorname{Ker}(\rho_I)$. This implies that there exist $s_1, \dots, s_t \in S_2$ such that 
\[
\overline{x_\delta} \, e_1 = \overline{s_1} \, f(e_1) + \cdots + \overline{s_t} \, f(e_t).
\]
This then yields $x_\delta + \sum_{\beta=1}^t s_\beta \, \psi_{(\beta,1)} \in J_2$. Applying Lemma \ref{lema4}, we get that there is $\beta \in [t]$ such that  $\psi_{(\beta,1)}^{\ast,1}(\vec{e_\delta}) = 1$. Hence, $x_\delta \in (x_\omega \colon \omega\in \Omega)$, which is a contradiction.

\item Let $I$ be a non-zero finitely 2--presented ideal of $R_3$, and consider an epimorphism $\rho_I \colon R_3^{n} \twoheadrightarrow I$, where $n \coloneqq \mu(I)$. Let us denote $\rho_I(e_\alpha) = \overline{q_\alpha}$, for all $\alpha = 1, \dots, n$. Similar to part (1), in order to obtain a contradiction, we suppose that the representatives of the generators $\overline{q_\alpha}$ of $I = {\rm Im}(\rho_I)$ satisfy $q_\alpha \in S^{\ast}_3$, for all $\alpha \in [n]$. Again, we only analyze the case $\alpha = 1$, for which we have eight cases regarding the decompositions of $q_1^{\ast,1}$ in terms of the variables $x_0$, $x_1$, $x_2$ and homogeneous polynomials of degree $1$, say $p\in \mathbb{F}_2[x_3,x_4,\dots]$:
\begin{enumerate}[(1)]
\item[$\bullet$] \underline{Case 1}: $q_1^{\ast,1} = x_0 + p$;

\item[$\bullet$] \underline{Case 2}: $q_1^{\ast,1} = x_1 + p$;

\item[$\bullet$] \underline{Case 3}: $q_1^{\ast,1} = x_2 + p$;

\item[$\bullet$] \underline{Case 4}: $q_1^{\ast,1} = x_0 + x_1 + p$;

\item[$\bullet$] \underline{Case 5}: $q_1^{\ast,1} = x_0 + x_2 + p$;

\item[$\bullet$] \underline{Case 6}: $q_1^{\ast,1} = x_1 + x_2 + p$;

\item[$\bullet$] \underline{Case 7}: $q_1^{\ast,1} = x_0 + x_1 + x_2 + p$;

\item[$\bullet$] \underline{Case 8}: $q_1^{\ast,1} = p$.
\end{enumerate}
Consider Setting \ref{setting3}. Using (3) and (4) in Case 2, (3) and (5) in Case 3, (3) and (9) in Case 4, (3) and (8) in Case 5, (3) and (6) in Case 6, (3), (4) and (8) in Case 7, and (3) in Case 8, we deduce that there are infinitely many $x_\delta \in S_3$ such that $\overline{x_\delta} \, \overline{q_1} = \overline{0}$. By an argument similar to that of part (1), Cases 2 to 8 will give a contradiction. Thus, it remains to analyze Case 1 where $q_1^{\ast,1} = x_0 + p$, for which $\overline{x_5} \, e_1 \in \operatorname{Ker}(\rho_I)$. Now, from Lemma \ref{lem:key} there exists an exact sequence in ${\rm Mod}(R_3)$ of the form:
\[
R^{\mu(\operatorname{Ker}(\rho_I))}_3 \xrightarrow{\iota \, \pi} R^n_3 \xrightarrow{\rho_I} I \to 0
\]
where $\pi \colon R^{\mu(\operatorname{Ker}(\rho_I))}_3 \twoheadrightarrow \operatorname{Ker}(\rho_I)$ is an epimorphism such that $\pi(e_1) = \overline{x_5} \, e_1$, and $\iota \colon \operatorname{Ker}(\rho_I) \hookrightarrow R^n_3$ denotes the corresponding inclusion. Notice that, by assumption, $\operatorname{Ker}(\pi)$ is finitely generated, and so we can consider an epimorphism 
\[
f \coloneqq \rho_{\operatorname{Ker}(\pi)} \colon R_3^{\mu(\operatorname{Ker}(\pi))}\twoheadrightarrow \operatorname{Ker}(\pi).
\] 
For simplicity, let us set 
\[
m \coloneqq \mu(\operatorname{Ker}(\pi)), \, \, t \coloneqq \mu(\operatorname{Ker}(\rho_I)) \, \, \text{and} \, \, f(e_\beta) \coloneqq (\overline{\psi_{(\beta,1)}},\dots,\overline{\psi_{(\beta,t)}}),
\] 
for each $\beta \in [m]$. From the fact that $\pi$ is defined on a finitely generated and free $R_3$-module whose rank $\mu(\operatorname{Ker}(\rho_I))$ coincides with the smallest number of generators of $\operatorname{Ker}(\rho_I)$, we obtain by Lemmas \ref{lem: mini} and \ref{lem:five-properties} (4) that each $\psi_{(\beta,j)} \in S_3^{\ast}$. Thus, there exists a finite subset $\Omega \subseteq \mathbb{Z}_{\geq 0}$ such that $\psi_{(\beta,j)} \in (x_\omega \colon \omega\in \Omega)$ (the ideal of $S_3$ generated by the variables $x_\omega$), for all $\beta \in [m]$ and $j \in [t].$ Now, we choose $x_\delta \in S_3$ such that $x_{\delta}\notin (x_\omega \colon \omega\in \Omega)$ and $\overline{x_\delta} \, \overline{x_5} = \overline{0}$. Thus, $\overline{x_\delta}\cdot e_1 \in \operatorname{Ker}(\pi)$. This implies that there exist $s_1, \dots, s_m \in S_3$ such that 
\[
\overline{x_\delta} \, e_1=\overline{s_1} \, f(e_1) + \cdots + \overline{s_m} \, f(e_m).
\]
This then yields $x_\delta + \sum_{\beta=1}^m s_\beta \, \psi_{(\beta,1)} \in J_3$. Applying Lemma \ref{lema4}, we get that there is $\beta \in [m]$ such that  $\psi_{(\beta,1)}^{\ast,1}(\vec{e_\delta}) = 1$. Hence, $x_\delta \in (x_\omega \colon \omega\in \Omega)$ which is a contradiction.   
\end{enumerate}
\end{proof}

\begin{remark}\label{rmk:table}
Theorems \ref{thm:no-i-coh} and \ref{thm:debil2} give an example of a weakly $2$--coherent ring $R_2$ which is not $2$--coherent, and of a weakly $3$--coherent ring $R_3$ which is not $3$--coherent. Following the ideas behind the construction of $R_2$ and $R_3$, one may expect to have for any $n > 1$ an example of a commutative weakly $n$--coherent ring of the form $R_n \coloneqq S_n / J_n$ which is not $n$--coherent. The key step is to control the relations declared in the definition of the ideal $J_n$. However, the computational complexity behind this procedure for $n \geq 4$ is beyond the scope of the present paper. On the other hand, we expect that such rings $R_n$ can be built after the arguments detailed in the constructions of $R_2$ and $R_3$ above. The following table can help to note this:
\begin{center}
    \begin{tabular}{ | c | c | c | c | c | }
    \hline
    {\bf Rings} & {\bf f.g. ideals} & {\bf f.p. ideals} & {\bf ideals of type FP${}_2$} & $\cdots$ \\ \hline \hline
   $R_2$ & $\begin{array}{c} \textrm{infinitely many} \\ \textrm{ideals of} \\ \textrm{this type} \end{array}$ & $0$ and $R_2$ & $0$ and $R_2$ & $\cdots$ \\ \hline
   $R_3$ & $\begin{array}{c} \textrm{infinitely many} \\ \textrm{ideals of} \\ \textrm{this type} \end{array}$ & $\begin{array}{c} (\overline{x_0}) \\ \textrm{(principal, induced by the variables)} \\ \textrm{(and not of type $\text{FP}_2$)} \end{array}$ & $0$ and $R_3$ & $\cdots$ \\ \hline
   $\vdots$ & $\vdots$ & $\vdots$ & $\vdots$ & $\ddots$ \\
    \hline
    \end{tabular}
\end{center} 

\mbox{}

Keeping the previous comments in mind, we want to point out that the key idea behind the construction of the rings $R_2$ and $R_3$ has to do with looking for conditions in a ring so that non-trivial ideals are not finitely presented ($n = 2$) or not finitely $2$-presented ($n = 3$). In Theorem \ref{thm:characterization_ideal_FP} below we provide necessary and sufficient conditions so that finitely generated ideals are finitely presented. Suppose one wants to find a weakly $n$--coherent ring which is not $n$--coherent. If we look for examples of rings which are not $n$--coherent for any $n \geq 1$, one has for instance \cite[Ex. 1.4]{BP17}. This is an example of a quotient polynomial ring with the particular feature that for each $n$ one can find a finitely $n$--presented principal ideal (generated by one of the variables) which is not finitely ($n$+1)--presented. So in order to find a counter-example of a weakly $n$--coherent ring which is not $n$--coherent, one should avoid this situation, that is, one does not want ``non--$n$--coherence'' to be implied from principal ideals. Thus, let us say that one wants a counter-example for $n = 3$. The proposed procedure will be to find a ring such that there is at least one principal ideal generated by a variable which is finitely presented but not finitely $2$--presented (namely $(\overline{x_0})$), and such that the only finitely $2$--presented ideals are the trivial ones, as displayed in the previous table. 
\end{remark}


\subsection*{Descriptions of finitely presented ideals}

The purpose of this subsection is to observe that non-cyclic finitely presented ideals of a ring are, in general, difficult to find, let alone finitely $n$--presented ideals with $n > 1$. In other words, non-cyclic ideals of higher finite type are scarce in general, as the table in Remark \ref{rmk:table} suggests.  

The following concept of being sub-finitely generated relative to a fixed module will be key in the descriptions of finitely presented ideals displayed below.

\begin{definition}\label{def:SFG}
Let $R$ be a ring, $M$ be a left $R$-module, and $N$ be a submodule of $M$ (from now on denoted $N \le M$). We say that $N$ is \textbf{$\bm{M}$-sub-finitely generated} if there exists a finitely generated submodule $N'$ of $M$ such that $N \le N'$. 
\end{definition}

For any left $R$-module $M$, let 
\[
\mathsf{SFG}(M) \coloneqq \{ N \le M \, \text{:} \, \text{$N$ is $M$-sub-finitely generated} \}.
\]

\begin{remark}\label{rmk:first_properties_SFG}
We point out some immediate properties of $\mathsf{SFG}(M)$. First, note that $\mathsf{SFG}(M)$ is pointed (that is, $0 \in \mathsf{SFG}(M)$) and closed under taking submodules. If $M$ is finitely generated, then $\mathsf{SFG}(M)$ coincides with the set of all submodules of $M$. Moreover, $M$ is finitely generated if, and only if, $M$ is $M$-sub-finitely generated.
\end{remark}

\begin{lemma}\label{lem: fp1}  
If $0 \to A\xrightarrow{f} B \to C\to 0$ is a short exact sequence in $\Mod(R)$, then $B\in \mathsf{FP}_0(R)$ if, and only if, $C\in \mathsf{FP}_0(R)$ and $f(A)\in \mathsf{SFG}(B)$.
\end{lemma}

\begin{proof}
The ``only if'' part is clear. For the ``if'' part, if $C\in \mathsf{FP}_0(R)$ and $f(A)\in \mathsf{SFG}(B)$, then there exists $B'\le B$ such that $f(A) \leq B'$ and $B'\in \mathsf{FP}_0(R)$. Since $f(A) \leq B' \leq B$, we can consider
\[
f^{|\_{B'}} \colon A \to B',
\]
the corestriction of $f$ onto $B'$, given by
\[
f^{|\_{B'}}(a) = f(a).
\]
Then, the following diagram commutes:
\[
\begin{tikzcd}[column sep=large, row sep=large]
& A \arrow[r, "f"] \arrow[d, "f^{|\_{B'}}"] & B  \arrow[d, equal] &   \\
& B' \arrow[r, hook] & B &  
\end{tikzcd}
\]
Then, by the universal property of cokernels, there exists a unique homomorphism $\theta \colon C \to B/B'$ such that the following diagram commutes:
\[
\begin{tikzcd}[column sep=large, row sep=large]
 & 0\arrow[r]  & A \arrow[r, "f"] \arrow[d, "f^{|\_{B'}}"] & B \arrow[r, two heads] \arrow[d, equal] & C \arrow[r] \arrow[d, dashed, "\theta" ] & 0 & \\
 & 0\arrow[r]   & B' \arrow[r, hook] & B \arrow[r, two heads ] & B/B' \arrow[r] & 0 &
\end{tikzcd}
\]
Since \(\theta\) is an epimorphism, \(B/B'\in\mathsf{FP}_0(R)\). Hence, \(B\in\mathsf{FP}_0(R)\).
\end{proof}

\begin{notation}
Let $M$ be a left $R$-module. For any collection $a_1, \dots, a_k$ of elements in $M$ with $k \in \mathbb{Z}_{\geq 1}$, we denote
\[
\mathsf{Ann}_R(a_1, \dots, a_k) \coloneqq \{(r_1, \dots, r_k) \in R^k \, \, {\rm :} \, \, r_1a_1 + \dots + r_ka_k = 0\}.
\]
Note that $\mathsf{Ann}_R(a_1, \dots, a_k)$ is a submodule of $R^k$. Furthermore, any permutation of the elements $a_1, \dots, a_k$ yields an isomorphic submodule.
\end{notation}

\begin{theorem}\label{thm:characterization_ideal_FP}
Let $R$ be a ring and $I = Ra_1 + \dots + Ra_k$ be a finitely generated left ideal of $R$, with $k \in \mathbb{Z}_{\geq 1}$ and $a_i \in R$ for all $1 \le i \le k$. Then, $I$ is finitely presented if, and only if, the following conditions hold:
\begin{enumerate}[(i)]
\item $\mathsf{Ann}_R(a_1,\dots, a_{k-1})\times \mathsf{Ann}_R(a_k) \in \mathsf{SFG}(\mathsf{Ann}_R(a_1,\dots ,a_{k}))$. 
\item $(Ra_1 +\cdots + Ra_{k-1})\cap Ra_k$ is finitely generated. 
\end{enumerate}
\end{theorem}

\begin{proof} 
Consider the exact sequence
\begin{align}\label{sec:ann}
0 & \to \mathsf{Ann}_R(a_1,\dots,a_k) \to R^k \xrightarrow{\,\pi\,} I \to 0
\end{align}
where $\pi\colon R^k\twoheadrightarrow I$ is the epimorphism defined by
\[
\pi(r_1,\ldots,r_k) \coloneqq r_1a_1+\cdots+r_ka_k, \, \, \text{for every $(r_1,\ldots,r_k) \in R^k$}.
\]
This yields the commutative exact diagram
\[
\begin{tikzpicture}[description/.style={fill=white,inner sep=2pt}] 
\matrix (m) [matrix of math nodes, row sep=2.3em, column sep=2.3em, text height=1.25ex, text depth=0.25ex] 
{ 
{} & \mathsf{Ann}_R(a_1,\dots,a_{k-1}) \times \mathsf{Ann}_R(a_k) & \mathsf{Ann}_R(a_1,\dots,a_{k-1}) \times \mathsf{Ann}_R(a_k) & {} & {} \\
0 & \mathsf{Ann}_R(a_1,\dots,a_k) & R^k & I & 0 \\
0 & \operatorname{Ker}(\Sigma) & (Ra_1+\cdots + Ra_{k-1}) \times Ra_k & I & 0 \\
}; 
\path[->]
(m-2-1) edge (m-2-2) (m-2-2) edge node[above] {\footnotesize$\iota_\pi$} (m-2-3) (m-2-3) edge node[above] {\footnotesize$\pi$} (m-2-4) (m-2-4) edge (m-2-5)
(m-3-1) edge (m-3-2) (m-3-2) edge node[above] {\footnotesize$j$} (m-3-3) (m-3-3) edge node[above] {\footnotesize$\Sigma$} (m-3-4) (m-3-4) edge (m-3-5)
(m-2-2) edge node[left] {\footnotesize$\overline{q}$} (m-3-2) (m-2-3) edge node[left] {\footnotesize$q$} (m-3-3) (m-2-4) edge (m-3-4)
;
\path[>->]
(m-1-2) edge node[left] {\footnotesize$\iota$} (m-2-2) (m-1-3) edge node[left] {\footnotesize$\iota_q$} (m-2-3)
;
\path[-,font=\scriptsize]
(m-1-2) edge [double, thick, double distance=2pt] (m-1-3)
(m-2-4) edge [double, thick, double distance=2pt] (m-3-4)
;
\end{tikzpicture}
\]  
where 
\[
q(r_1,\ldots,r_k)= (r_1a_1 +\cdots + r_{k-1}a_{k-1}, r_ka_k)
\]
and 
\[
\Sigma(x, y) = x + y
\] 
with $x \in Ra_1+\cdots + Ra_{k-1}$ and $y \in Ra_k$. Note that 
\[
{\rm Ker}(\Sigma) \simeq (Ra_1+\cdots +Ra_{k-1}) \cap Ra_k.
\]
Moreover, by the universal properties of kernels, there exists an induced map $\overline{q}$ satisfying
\[
\overline{q} = (q \, \iota_{\pi})^{|\_{\mathsf{Img}(q \, \iota_{\pi})}}. 
\]
Now, by the exact sequence \eqref{sec:ann}, it follows that $I$ is finitely presented if and only if $\mathsf{Ann}_R(a_1,\dots,a_k)$  is finitely generated. Then, applying Lemma \ref{lem: fp1} to the short exact sequence
\[
0 \to \mathsf{Ann}_R(a_1,\dots,a_{k-1}) \times \mathsf{Ann}_R(a_k) \xrightarrow{\iota} \mathsf{Ann}_R(a_1,\dots,a_k) \xrightarrow{\overline{q}} (Ra_1+\cdots +Ra_{k-1})\cap Ra_k \to 0,
\]
we can note that $I$ is finitely presented if, and only if, $(Ra_1+\cdots +Ra_{k-1})\cap Ra_k$ is finitely generated and $\mathsf{Ann}_R(a_1,\dots,a_{k-1})\times \mathsf{Ann}_R(a_k) \in \mathsf{SFG}(\mathsf{Ann}_R(a_1,\dots,a_k))$.
\end{proof}

\begin{remark}\label{rmk:characterization_ideal_FP}
As (integral) domains will be important in the following subsection, it is worth noticing from the previous theorem that if $R$ is a domain and $I = Ra_1 + Ra_2$ is a finitely generated left ideal of $R$, then $I$ is finitely presented if, and only if, $Ra_1 \cap Ra_2$ is finitely generated. Indeed, since $R$ is a domain, the elements $a_1$ and $a_2$ are torsion--free, and so each annihilator $\mathsf{Ann}_R(a_i)$ is null. 
\end{remark}


\subsection*{Finitely $\bm{n}$--presented torsion and torsion--free modules over domains}

In the previous subsection, we noticed that non-cyclic ideals of higher finite type are difficult to find. In the non-cyclic case, we may have situations which are easier to handle, as the one described in Remark \ref{rmk:characterization_ideal_FP}. From these observations, we now aim to study when certain finitely $n$--presented torsion modules over an integral domain are finitely ($n$+1)--presented. Moreover, we show that ($n$+1)--coherence for an integral domain can be obtained if every finitely $n$--presented torsion module over it is finitely ($n$+1)--presented.

Throughout this subsection, $R$ denotes a domain. Consider from the preliminaries the torsion pair $\mathbf{t} = (\mathsf{T,F})$ formed by the class $\mathsf{T}$ of torsion $R$-modules, and the class $\mathsf{F}$ of torsion--free $R$-modules. Note that since $R$ is a domain, $R$ is torsion--free as an $R$-module. Consequently, for every $k \in \mathbb{Z}_{\geq 1}$, the free $R$-module $R^k$ is torsion--free, and so is every submodule of it.

\begin{proposition}\label{prop:torsion-free}
Let $R$ be a weakly $n$--coherent domain. Then, every finitely $n$--presented torsion--free $R$-module of the form $M = Rx_1 + Rx_2$ is finitely ($n$+1)--presented.  
\end{proposition}

\begin{proof}
The result is clear if $M = 0$. Thus, we may assume that $M \ne 0$. In particular, since $M = Rx_1 + Rx_2$, we may assume that $x_2\ne 0$. Then, we have the exact sequence
\[
0 \to  \mathsf{Ann}_R(x_1,x_2) \xrightarrow{\iota} R^2 \xrightarrow{\,\pi\,} M \to  0.
\]
where $\iota$ is the inclusion and $\pi(r_1,r_2) = r_1x_1 + r_2x_2$ for every $(r_1, r_2) \in R^2$. Let $\rho_1 \colon R^2 \to R$ denote the canonical projection onto the first coordinate. We claim that  ${\rm Ker}(\rho_1 \, \iota) = 0$. To see this, let $(r_1,r_2) \in {\rm Ker}(\rho_1 \, \iota)$. Since $(r_1,r_2) \in \mathsf{Ann}_R(x_1,x_2)$, it follows that $r_1x_1 + r_2x_2 = 0$. On the other hand, we also have $r_1 = 0$, which implies that $r_2x_2 = 0$. Since $M$ is torsion--free and $x_2 \ne 0$ by assumption, we conclude that $r_2 = 0$. Consequently, $\mathsf{Im}(\rho_1 \, \iota) \simeq \mathsf{Ann}_R(x_1,x_2) \in \mathsf{FP}_{n-1}(R)$ since $M \in \mathsf{FP}_n(R)$. As $R$ is weakly $n$--coherent, it follows that $\mathsf{Ann}_R(x_1,x_2) \in \mathsf{FP}_{n}(R)$, and therefore $M \in \mathsf{FP}_{n+1}(R)$. 
\end{proof}

\begin{remark} 
A ring is left weakly $n$--coherent if every exact sequence of the form 
\[
R^{m_{n}} \to R^{m_{n-1}} \to \cdots \to R^{m_1} \to R \to R/I \to 0
\] 
can be extended to an exact sequence 
\[
R^{m_{n+1}} \to R^{m_{n}} \to R^{m_{n-1}} \to \cdots \to R^{m_1} \to R \to R/I \to 0.
\]
If in addition $R$ is a domain, Proposition \ref{prop:torsion-free} extends this fact to any exact sequence of the form 
\[
R^{m_n} \to R^{m_{n-1}} \to \cdots \to R^{m_1} \to R^2 \to M \to 0,
\] 
with $M$ torsion--free, that is, the previous $n$--presentation of $M$ can be extended to an exact sequence 
\[
R^{m_{n+1}} \to R^{m_n} \to R^{m_{n-1}} \to \cdots \to R^{m_1} \to R^2 \to M \to 0.
\] 
In other words, Proposition \ref{prop:torsion-free} shows that weakly $n$--coherent domains are somehow close to being $n$--coherent rings, having thus an approximation to a positive answer for Question \ref{q:ncoh} given by Dobbs, Kabbaj, Mahdou and Sobrani in \cite[Prop. 3.3]{DKMS99}, in the case $R$ is a domain. In this reference, the authors prove that weakly $n$--coherence and $n$--coherence\footnote{In \cite{DKMS99}, weakly $n$--coherent rings are called $n$--coherent, while strong $n$--coherent ring is the term for what we call $n$--coherent ring in the present paper.} are equivalent for domains $R$ satisfying either of two specific conditions called $P_n$ and $Q_n$ (see \cite[p. 11]{DKMS99} for details on how these conditions are defined). 
\end{remark}

\begin{proposition}
Let $R$ be a domain. If $\mathsf{T} \cap \mathsf{FP}_{n}(R) \subseteq \mathsf{FP}_{n+1}(R)$, then $R$ is ($n$+$1$)--coherent.
\end{proposition}

\begin{proof}
Let $M \in \mathsf{FP}_{n+1}(R)$, and consider a short exact sequence 
\[
0 \to K \longrightarrow R^t \to M \to 0,
\]
where $t \in \mathbb{Z}_{\geq 1}$ and $K \in \mathsf{FP}_{n}(R)$. Without loss of generality, we may assume that $K \neq 0$. Since $R$ is a domain, $S = R\setminus\{0\}$ is a multiplicatively closed set. Thus, we can consider the exact additive functor $S^{-1} \colon {\rm Mod}(R) \to {\rm Mod}(S^{-1}R)$ (see for instance \cite[Prop. 2.2.4 (2) \& (4)]{EJ00}), in order to obtain the following short exact sequence in $\Mod(S^{-1}R)$: 
\[
0 \to S^{-1}K \to (S^{-1}R)^t \to S^{-1}M \to 0.
\]
Now since $K$ is torsion--free, note that $S^{-1}K$ is a non-zero $S^{-1}R$-vector space with $\dim_{S^{-1}R}(S^{-1}K) \le t$. Thus, there exists a maximum number of $R$-linearly independent elements in $K$, denoted by $k_1,\dots,k_s$ for some $s\in[t]$. We then obtain the following commutative diagram with exact rows:
\[
\begin{tikzpicture}[description/.style={fill=white,inner sep=2pt}] 
\matrix (m) [matrix of math nodes, row sep=2.3em, column sep=2.3em, text height=1.25ex, text depth=0.25ex] 
{ 
0 & R_{k_1} + \cdots + R_{k_s} & R^{t} & Z & 0 \\
0 & K & R^t & M & 0 \\
}; 
\path[->]
(m-1-1) edge (m-1-2) (m-1-2) edge (m-1-3) (m-1-3) edge (m-1-4) (m-1-4) edge (m-1-5)
(m-2-1) edge (m-2-2) (m-2-2) edge (m-2-3) (m-2-3) edge (m-2-4) (m-2-4) edge (m-2-5);
\path[>->]
(m-1-2) edge (m-2-2)
;
\path[->>]
(m-1-4) edge (m-2-4)
;
\path[-,font=\scriptsize]
(m-1-3) edge [double, thick, double distance=2pt] (m-2-3)
;
\end{tikzpicture}
\]  
Note that $S^{-1}(K/(Rk_1 + \cdots + Rk_s)) = 0$, and so it follows that $K / (Rk_1 + \cdots + Rk_s)$ is a torsion module. Moreover, since $Rk_1 +\cdots + Rk_s$ is a finitely generated and free $R$-module, and $K \in \mathsf{FP}_{n}(R)$, we have that $K / (Rk_1 + \cdots + Rk_s) \in \mathsf{FP}_{n}(R)$. Then, $K / (Rk_1 + \cdots + Rk_s) \in \mathsf{FP}_{n+1}(R)$ by assumption. On the other hand, since $Z \in \mathsf{FP}_{\infty}(R)$, we conclude from the exact sequence
\[
0 \to K / (Rk_1 + \cdots + Rk_s) \to Z \to M \to 0
\]
that $M\in \mathsf{FP}_{n+2}(R)$.
\end{proof}


\section{Injective and flat modules relative to ideals of finite type}\label{sec:relative_flat_inj} 

In this section, our goal is to describe part of the relative homological algebra associated to ideals of finite type. Specifically, we introduce below classes of injective and flat modules relative to such ideals, and describe the homological properties of these modules, which we shall refer to as \emph{Baer $\text{FP}_n$-injective} and \emph{Baer $\text{FP}_n$-flat} modules. Furthermore, additional properties of these modules will be relevant to characterize weakly $n$--coherent rings later in Section \ref{sec:characterizations}.

\begin{definition}\label{def:almost_Fn-injective} ~\
\begin{enumerate}[(1)]
\item An $R$-module $M$ is \textbf{Baer $\bm{\textrm{FP}_n}$-injective} if every $R$-homomorphism $I \to M$ can be extended to an $R$-homomorphism $R \to M$ whenever $I$ is a finitely ($n$-1)--presented ideal of $R$. In other words, for every finitely ($n$-1)--presented ideal $I \lhd R$, $M$ is injective with respect to the canonical short exact sequence $I \rightarrowtail R \twoheadrightarrow R / I$. 

\item We say that an $R^{\rm op}$-module $N \in \Mod(R^{\rm op})$ is \textbf{Baer $\bm{\textrm{FP}_n}$-flat} if for every finitely ($n$-1)--presented ideal $I \triangleleft R$, the induced canonical $\mathbb{Z}$-homomorphism $$N \otimes_R I \to N \otimes_R R$$ is injective. 
\end{enumerate}
\end{definition}

The classes of Baer $\text{FP}_n$-injective $R$-modules and Baer $\textrm{FP}_n$-flat $R^{\rm op}$-modules will be denoted by $\mathsf{BI}_n(R)$ and $\mathsf{BF}_n(R^{\rm op})$, respectively.

\begin{remark}\label{rmk:almost_Fn-inj} ~\
\begin{enumerate}[(1)]
\item The containments $\mathsf{I}(R) \subseteq \mathsf{BI}_n(R)$, $\mathsf{F}_0(R^{\rm op}) = \mathsf{F}_1(R^{\rm op}) \subseteq \mathsf{BF}_n(R^{\rm op})$, $\mathsf{I}_{n}(R) \subseteq \mathsf{BI}_n(R)$ and $\mathsf{F}_{n}(R^{\rm op}) \subseteq \mathsf{BF}_n(R^{\rm op})$ hold for every $n \in \mathbb{Z}_{\geq 0}$. Here, $\mathsf{I}_n(R)$ and $\mathsf{F}_n(R^{\textrm{op}})$ denote the classes of \textbf{$\bm{\text{FP}_n}$-injective} $R$-modules and \textbf{$\bm{\text{FP}_n}$-flat} $R^{\rm op}$-modules (see \cite[Defs. 3.1 \& 3.2]{BP17}), and are defined as:
\[
\mathsf{I}_n(R) \coloneqq [\mathsf{FP}_n(R)]^{\perp_1} \, \, \text{and} \, \, \mathsf{F}_n(R^{\textrm{op}}) \coloneqq {}^{\top_1}[\mathsf{FP}_n(R)].
\] 

\item The cases $n = 1$ and $n = 2$ correspond to the concepts of \textbf{F-injective} and \textbf{almost F-injective} modules studied by Gupta and Zhu in \cite{Gupta69} and \cite{Zhu14}, respectively. In \cite{Zhu14}, the author also studies the class of \textbf{almost flat} modules, which corresponds to Baer $\textrm{FP}_2$-flat modules. For the case $n = 1$, on the other hand, a very well known result asserts that $\mathsf{BF}_1(R^{\rm op})$ is the class of flat $R^{\rm op}$-modules (see for instance Lam's \cite[4.12 Modified Flatness Test]{Lam99}). 
\end{enumerate}
\end{remark}

\begin{proposition}\label{prop:properties_Baer_injective_flat}
The following assertions hold true for $n \in \mathbb{Z}_{\geq 2}$:
\begin{enumerate}[(1)]
\item Let $\mathsf{c.FP}_n(R)$ denote the class of finitely $n$--presented cyclic $R$-modules. Then, 
\[
\mathsf{BI}_n(R) = [\mathsf{c.FP}_n(R)]^{\perp_1} \, \, \text{and} \, \, \mathsf{BF}_n(R^{\rm op}) = {}^{\top_1}[\mathsf{c.FP}_n(R)].
\]

\item $\mathsf{BI}_n(R)$ is closed under products, extensions and direct summands, and $\mathsf{BF}_n(R^{\rm op})$ is closed under extensions, direct summands and direct limits. 

\item $({}^{\perp_1}[\mathsf{BI}_n(R)],\mathsf{BI}_n(R))$ is a complete cotorsion pair cogenerated by a set. In particular, every $R$-module has a Baer $\text{FP}_n$-injective special pre-envelope.

\item $\mathsf{BI}_n(R)$ is closed under direct limits (in particular, under coproducts) and $\mathsf{BF}_n(R^{\rm op})$ is closed under products. 

\item $(\mathsf{BI}_n(R),\mathsf{BF}_n(R^{\rm op}))$ is a (co)product closed duality pair.

\item $(\mathsf{BF}_n(R^{\rm op}),\mathsf{BI}_n(R))$ is a product closed complete duality pair.

\item $\mathsf{BI}_n(R)$ and $\mathsf{BF}_n(R^{\rm op})$ are closed under pure submodules and pure quotients, covering and pre-enveloping, and $(\mathsf{BF}_n(R^{\rm op}),[\mathsf{BF}_n(R^{\rm op})]^{\perp_1})$ is a perfect cotorsion pair in $\Mod(R^{\rm op})$. 
\end{enumerate}
\end{proposition}

\begin{proof}
The first part is a direct consequence of Definition \ref{def:almost_Fn-injective}. Part (2), on the other hand, follows by (1). Regarding part (3), note that $\mathsf{c.FP}_n(R)$ is a skeletally small class of $R$-modules. Then, Eklof and Trlifaj's Theorem implies that the cotorsion pair cogenerated by $\mathsf{c.FP}_n(R)$, namely $({}^{\perp_1}[\mathsf{BI}_n(R)],\mathsf{BI}_n(R))$, is complete. Parts (4), (5) and (6) can be deduced using \cite[Thm. 2]{Brown}, \cite[Thm. 3.2.13]{EJ00} and \cite[Thm. 3.2.1]{EJ00}, respectively. Finally, part (7) follows from (5) and (6), and using the properties of duality pairs recalled in Section \ref{sec:prelims}.
\end{proof}


\section{Characterizations of weakly $n$--coherent, weakly $n$--hereditary and weakly $n$--von Neumann regular rings}\label{sec:characterizations} 

In this section we aim to characterize the classes of weakly $n$--coherent, weakly $n$--hereditary and weakly $n$--regular rings, and also to seek conditions under which these rings are $n$--coherent, $n$--hereditary and $n$--regular, respectively. These conditions will be stated in terms of certain properties of the classes $\mathsf{BI}_n(R)$ and $\mathsf{BF}_n(R^{\textrm{op}})$, but also of their relation with the classes $\mathsf{I}_n(R)$ and $\mathsf{F}_n(R^{\textrm{op}})$ (see Remark \ref{rmk:almost_Fn-inj} (1)). For the rest of the paper, we assume that $n \in \mathbb{Z}_{\geq 2}$ unless otherwise stated.


\subsection*{Descriptions of weakly $\bm{n}$--coherent rings}

Let us start with the following lemma.

\begin{lemma}\label{lem:almost_eq}
The following are equivalent for every finitely ($n$-1)--presented ideal $I \lhd R$:
\begin{enumerate}[(a)]
\item $I$ is finitely $n$--presented.

\item $R/I \in {}^{\perp_1}[\mathsf{BI}_{n+1}(R)]$.

\item $R/I \in [\mathsf{BF}_{n+1}(R^{\rm op})]^{\top_1}$.
\end{enumerate}
\end{lemma}

\begin{proof} 
The equivalence between (b) and (c) is a consequence of Proposition \ref{ref:symmetric_FP2}. The implication (a) $\Rightarrow$ (b) is immediate, while (b) $\Rightarrow$ (a) follows applying \cite[Lem. 5.2]{BP17} and using the containment ${}^{\perp_1}[\mathsf{BI}_{n+1}(R)] \subseteq {}^{\perp_1}[\mathsf{I}_{n+1}(R)]$.
\end{proof}

\begin{proposition}\label{prop:almost_eq} 
The following assertions are equivalent:
\begin{enumerate}[(a)]
\item $R$ is weakly $n$--coherent.

\item $\mathsf{BI}_{n+1}(R) = \mathsf{BI}_{n}(R)$.

\item $\mathsf{BF}_{n+1}(R^{\rm op}) = \mathsf{BF}_{n}(R^{\rm op})$.
\end{enumerate}
\end{proposition}

\begin{proof}
Note that the containments $\mathsf{BI}_{n+1}(R) \supseteq \mathsf{BI}_{n}(R)$ and $\mathsf{BF}_{n+1}(R^{\rm op}) \supseteq \mathsf{BF}_{n}(R^{\rm op})$ always hold, and that (b) and (c) are equivalent by parts (5) and (6) of Proposition \ref{prop:properties_Baer_injective_flat}. On the other hand, the implication (a) $\Rightarrow$ (b) is straightforward, while (a) $\Leftarrow$ (b) follows by Lemma \ref{lem:almost_eq}.
\end{proof}

Notice that the previous equivalence is not as complete as the one stated in \cite[Thms. 5.5 \& 5.6]{BP17}. For instance, we are not aware whether any of the previous assertions (a), (b) or (c) is equivalent to stating that $\mathsf{BI}_{n}(R)$ is coresolving. Recall that a class of $R$-modules is \emph{coresolving} if it is closed under extensions, under cokernels of monomorphisms between its objects, and if it contains the class of injective $R$-modules. \emph{Resolving classes}, on the other hand, are defined dually. From the previous results and standard arguments, one can note the following result which describes when $\mathsf{BI}_{n}(R)$ is a coresolving class.

\begin{proposition} 
The following assertions are equivalent:
\begin{enumerate}[(a)]
\item $\mathsf{BI}_{n}(R)$ is coresolving.

\item $\mathsf{BI}_{n}(R)$ is cosyzygy closed, that is, every injective cosyzygy of any $R$-module in $\mathsf{BI}_{n}(R)$ belongs to $\mathsf{BI}_{n}(R)$.

\item $I \in {}^{\perp_1}[\mathsf{BI}_n(R)]$ for every ideal $I \lhd R$ with $I \in \mathsf{FP}_{n-1}(R)$.

\item $E(M)/M \in \mathsf{BI}_{n}(R)$ for every $M \in \mathsf{BI}_{n}(R)$.

\item $\mathsf{BF}_n(R^{\rm op})$ is resolving.

\item $\mathsf{BF}_n(R^{\rm op})$ is syzygy closed, that is, every flat syzygy of any $R^{\rm op}$-module in $\mathsf{BF}_n(R^{\rm op})$ belongs to $\mathsf{BF}_n(R^{\rm op})$.

\item $I \in [\mathsf{BF}_n(R^{\rm op})]^{\top_1}$ for every ideal $I \lhd R$ with $I \in \mathsf{FP}_{n-1}(R)$.

\item $K \in \mathsf{BF}_n(R^{\rm op})$ for every $N \in \mathsf{BF}_n(R^{\rm op})$, where $K$ is the kernel of the flat cover $F(N) \twoheadrightarrow N$.
\end{enumerate}
\end{proposition}


\subsection*{Descriptions of weakly $\bm{n}$--hereditary rings}

Regarding weakly $n$--hereditary rings, we have the following equivalence. Unlike for weakly $n$--coherent rings, for these rings we will be able to show the whole set of descriptions as in \cite[Lem. 3.2, Thms. 4.6, 5.3 \& 5.5]{BravoParra}. We shall need the following homological dimensions.

\begin{definition}
The \textbf{Baer $\bm{\text{FP}_n}$-injective} and \textbf{Baer $\bm{\text{FP}_n}$-flat} dimensions of $M \in \Mod(R)$ and $N \in \Mod(R^{\rm op})$ are defined and denoted as the following values:
\begin{align*}
{\rm B.id}_n(M) & \coloneqq \inf\{ m \in \mathbb{Z}_{\geq 0} \ \text{ : } \ {\rm Ext}^{m+1}_R(R/I,M) = 0 \text{ for every } I \lhd R \text{ with } I \in \mathsf{FP}_{n-1}(R) \}, \\
{\rm B.fd}_n(N) & \coloneqq \inf\{ m \in \mathbb{Z}_{\geq 0} \ \text{ : } \ {\rm Tor}_{m+1}^R(N,R/I) = 0 \text{ for every } I \lhd R \text{ with } I \in \mathsf{FP}_{n-1}(R) \}.
\end{align*}
\end{definition}

\begin{proposition}\label{theo:description_wnhereditary}
The following are equivalent:
\begin{enumerate}[(a)]
\item $R$ is weakly $n$--hereditary.

\item ${\rm pd}(R/I) \leq 1$ for every finitely ($n$-1)--presented ideal $I \lhd R$.

\item ${\rm fd}(R/I) \leq 1$ for every finitely ($n$-1)--presented ideal $I \lhd R$.

\item $\mathsf{BI}_n(R)$ is closed under quotients (i.e., $\mathsf{BI}_n(R)$ is a torsion class). 

\item Quotients of injective $R$-modules are Baer $\text{FP}_n$-injective.

\item $\mathsf{BF}_n(R^{\rm op})$ is closed under submodules (i.e., $\mathsf{BF}_n(R^{\rm op})$ is a torsion--free class).

\item Submodules of flat $R^{\rm op}$-modules are Baer $\text{FP}_n$-flat.

\item ${\rm B.id}_n(M) \leq 1$ for every $M \in \Mod(R)$.

\item ${\rm B.fd}_n(N) \leq 1$ for every $N \in \Mod(R^{\rm op})$.

\item $\mathsf{BI}_n(R)$ is a tilting class.

\item $\mathsf{BF}_n(R^{\rm op})$ is a cotilting class. 
\end{enumerate}
\end{proposition}

\begin{proof}
The equivalence between the first nine assertions follows as \cite[Lem. 3.2 \& Thm. 4.6]{BravoParra}. The equivalence between (a), (j) and (k) presented next, on the other hand, differs from \cite[Thm. 5.5]{BravoParra}. It is clear from their definitions that tilting classes are closed under quotients, and that cotilting classes are closed under submodules, and hence we have the implications (j) $\Rightarrow$ (d) and (k) $\Rightarrow$ (f). On the other hand, (d) $\Rightarrow$ (j) follows by \cite[Thm. 6.1.4]{GT} since $\mathsf{BI}_n(R)$ is special pre-enveloping by Proposition \ref{prop:properties_Baer_injective_flat} (3). From parts (4) and (7) of this proposition, recall also that $\mathsf{BF}_n(R^{\rm op})$ is always covering and closed under direct products and direct summands, so if we assume (f), then $\mathsf{BF}_n(R^{\rm op})$ is also resolving and every $R^{\rm op}$-module in $[\mathsf{BF}_n(R^{\rm op})]^{\perp_1}$ has injective dimension $\leq 1$. It then follows by \cite[Thm. 8.1.19]{GT} that $\mathsf{BF}_n(R^{\rm op})$ is cotilting, that is, (k) holds. 
\end{proof}


\subsection*{Descriptions of weakly $\bm{n}$--regular rings}

The following result is similar to the description of $n$--regular rings proved in \cite{Zhu2012}.

\begin{proposition}\label{theo:description_wnregular}
The following are equivalent:
\begin{enumerate}[(a)]
\item $R$ is weakly $n$--regular.

\item $R / I$ is projective for every finitely ($n$-1)--presented ideal $I \lhd R$.

\item $\mathsf{BI}_n(R) = \Mod(R)$.

\item $\mathsf{BI}_n(R) \supseteq \mathsf{FP}_0(R)$.

\item $R$ is weakly $n$--hereditary and ${}_R R \in \mathsf{BI}_n(R)$. 

\item $R$ is weakly $n$--coherent and $\mathsf{BI}_n(R) \supseteq \mathsf{FP}_n(R)$.

\item $\mathsf{c.FP}_n(R) \subseteq \mathsf{F}_0(R)$.

\item $\mathsf{BF}_n(R^{\rm op}) = \Mod(R^{\rm op})$.

\item ${\rm Ext}^1_R(R/I,J) = 0$ for every pair of ideals $I, J \lhd R$ with $I$ finitely ($n$-1)--presented. 

\item ${\rm Ext}^1_R(R/I,I) = 0$ for every finitely ($n$-1)--presented ideal $I \lhd R$. 
\end{enumerate}
\end{proposition}

\begin{proof} 
The equivalence between (a), (b), (c), (i) and (j), and the implication (f) $\Rightarrow$ (a), are straightforward, while (b) $\Leftrightarrow$ (g) and (c) $\Rightarrow$ (e) are immediate from \cite[Prop. 3.2.12]{EJ00} and Proposition \ref{theo:description_wnhereditary}, respectively. The equivalence between (b) and (h), on the other hand, follows from the fact that $(\mathsf{BF}_n(R^{\rm op}),\mathsf{BI}_n(R))$ is a complete duality pair. The fact that every $R$-module is a direct limit of its finitely generated submodules implies the equivalence between (c) and (d). It remains to show that (e) implies (f). If we assume (e), then clearly $R$ is weakly $n$--coherent. Now let $F \in \mathsf{FP}_n(R)$. In particular, there is an epimorphism $R^m \twoheadrightarrow F$ from a finite coproduct of copies of $R$ to $F$. Since $\mathsf{BI}_n(R)$ is closed under coproducts, we have that $R^m \in \mathsf{BI}_n(R)$. On the other hand, since $\mathsf{BI}_n(R)$ is closed under quotients under the assumption that $R$ is weakly $n$--hereditary, the previous implies that $F \in \mathsf{BI}_n(R)$. 
\end{proof}


\subsection*{Weakly $\bm{n}$--regular rings that are $\bm{n}$--regular}

During the rest of this section, we focus on looking for necessary and sufficient conditions so that a weakly $n$--regular, weakly $n$--hereditary or weakly $n$--coherent ring is $n$--regular, $n$--hereditary or $n$--coherent, respectively. One of these conditions is the following relation:
\begin{align}
\mathsf{BI}_n(R) & = \mathsf{I}_n(R). \label{eqn:the_relation}
\end{align}

Let us commence by establishing when weakly $n$--regular rings are $n$--regular.

\begin{proposition}
Let $R$ be a weakly $n$--regular ring. Then, $R$ is $n$--regular if, and only if, $\mathsf{BI}_n(R) = \mathsf{I}_n(R)$.
\end{proposition}

\begin{proof}
Follows from Remark \ref{rmk:almost_Fn-inj} (1), Proposition \ref{theo:description_wnregular} and the characterization of $n$--regular rings proved in \cite{Zhu2012}. 
\end{proof}


\subsection*{Weakly $\bm{n}$--hereditary rings that are $\bm{n}$--hereditary}

In this section, kernels of cotorsion pairs will be important. Given a cotorsion pair $(\mathcal{A,B})$ in either $\Mod(R)$ or $\Mod(R^{\rm op})$, its \emph{kernel} is defined as the intersection $\omega = \mathcal{A} \cap \mathcal{B}$.

\begin{proposition}
Let $R$ be a weakly $n$--hereditary ring. Then, $\mathsf{BI}_n(R) = \mathsf{I}_n(R)$ if, and only if, $R$ is $n$--hereditary and ${}^{\perp_1}[\mathsf{I}_n(R)] \cap \mathsf{I}_n(R) \subseteq {}^{\perp_1}[\mathsf{BI}_n(R)] \cap \mathsf{BI}_n(R)$.
\end{proposition}

\begin{proof}
The ``only if'' part is clear by \cite[Thm. 4.6]{BravoParra} and Proposition \ref{theo:description_wnhereditary}. For the ``if'' part, it suffices to show that $\mathsf{BI}_n(R) \subseteq \mathsf{I}_n(R)$. So let $M \in \mathsf{BI}_n(R)$, and consider a short exact sequence $M \rightarrowtail E \twoheadrightarrow M'$ with $E \in \mathsf{I}_n(R)$ and $M' \in {}^{\perp_1}[\mathsf{I}_n(R)]$, which exists since $({}^{\perp_1}[\mathsf{I}_n(R)],\mathsf{I}_n(R))$ is a complete cotorsion pair (see \cite[Coroll. 4.2 (1)]{BP17}). Since $R$ is $n$--hereditary, $\mathsf{I}_n(R)$ is closed under quotients, and so $M' \in {}^{\perp_1}[\mathsf{I}_n(R)] \cap \mathsf{I}_n(R) \subseteq {}^{\perp_1}[\mathsf{BI}_n(R)] \cap \mathsf{BI}_n(R)$. Then, $M' \in {}^{\perp_1}[\mathsf{BI}_n(R)]$, and so the previous exact sequence splits, which in turn implies that $M$ is a direct summand of $E \in \mathsf{I}_n(R)$. Therefore, $M \in \mathsf{I}_n(R)$. 
\end{proof}


\subsection*{Weakly $\bm{n}$--coherent rings that are $\bm{n}$--coherent}

We note that the equality $\mathsf{BI}_n(R) = \mathsf{I}_n(R)$ is a sufficient condition for weakly $n$--coherent rings to be $n$--coherent.

\begin{proposition}
Let $R$ be a weakly $n$--coherent ring. If $\mathsf{BI}_n(R) = \mathsf{I}_n(R)$, then $R$ is $n$--coherent.
\end{proposition}

\begin{proof}
Since $R$ is a weakly $n$--coherent ring, $\mathsf{BI}_{n+1}(R) = \mathsf{BI}_n(R)$ by Proposition \ref{prop:almost_eq}, and then $\mathsf{I}_{n+1}(R) \subseteq \mathsf{BI}_{n+1}(R) = \mathsf{BI}_n(R) = \mathsf{I}_n(R) \subseteq \mathsf{I}_{n+1}(R)$. Hence, $\mathsf{I}_{n+1}(R) = \mathsf{I}_n(R)$, and so $R$ is $n$--coherent by \cite[Thm. 5.5]{BP17}.
\end{proof}

\begin{remark}\label{rmk:eq_does_not_hold}
Over coherent (= weakly $1$--coherent) rings, the equality \eqref{eqn:the_relation} was proved to be true (for $n = 1$) independently by Stenstr\"om \cite[Lem. 3.1]{Stenstrom70} and Megibben \cite[Thm. 4]{Megibben70}. In general, over a weakly $n$--coherent ring with $n > 1$, \eqref{eqn:the_relation} may fail. Indeed, for our rings $R_n$ with $n = 2, \, 3$ we can note that $\mathsf{BI}_n(R_n) = \Mod(R) \neq \mathsf{I}_n(R_n)$. 
\end{remark}


\section*{Declaration of AI usage}

The original results and proofs in \texttt{arXiv:2612.43125v1} were conceived and developed by the authors without the use of AI. After that version was announced, the authors used Claude (Opus 5.6, Anthropic) to check the mathematical arguments, potentially overlooked citations, and grammatical or typographical errors. Most of the resulting revisions were minor, except for the following:
\begin{enumerate}[(i)]
\item Claude found that Theorem 3.11 (2) was false for the ideal $J_3$ as originally defined, and proposed adding the generator $x_0 \, x_2 + x_1 \, x_5$ to the list in Setting \ref{setting3}. Lemmas \ref{lem:five-properties} to \ref{lem:key} are unaffected by this addition, and the original proof of Theorem \ref{thm:no-i-coh} (2) works in this new setting. 

\item Remark \ref{rmk:characterization_ideal_FP} was corrected, after Claude found a counterexample to its original statement.

\item Remark \ref{rmk:eq_does_not_hold} was added based on an observation provided by Claude.
\end{enumerate}
The authors have verified all of these changes and take full responsibility for the content of the manuscript.


\section*{Acknowledgements}

Part of this research was carried out while the first named author was visiting the Instituto de Matem\'atica y Estad\'istica ``Prof. Ing. Rafael Laguardia'' (Facultad de Ingenier\'ia - Universidad de la República) in June of 2026. He thanks IMERL--UdelaR faculty and staff for their hospitality and kindness.


\section*{Funding}

The first named author was supported by grant 
\[
\text{ANID+FONDECYT/REGULAR+1240253},
\] 
funded by Agencia Nacional de Investigaci\'on y Desarrollo and Fondo Nacional de Desarrollo Cient\'ifico y Tecnol\'ogico (Chile).

The authors were also supported by Apoyo a Proyectos de I+D, grant
\[
\text{22520240100305UD ``Condiciones de finitud en ideales de anillos''},
\] 
funded by CSIC - Comisi\'on Sectorial de la Investigaci\'on Cient\'ifica, Universidad de la Rep\'ublica. The second and third named authors also had partial support from the following institutions: ANII - Agencia Nacional de Investigaci\'on e Innovaci\'on, and PEDECIBA - Programa de Desarrollo de las Ciencias B\'asicas.


\bibliographystyle{alpha}
\bibliography{biblio_almost}

\begin{thebibliography}{DKMS99}

\bibitem[BEBE01]{BEBE01}
L.~Bican, R.~El~Bashir, and E.~Enochs.
\newblock All modules have flat covers.
\newblock {\em Bull. London Math. Soc.}, 33(4):385--390, 2001.

\bibitem[BGH14]{BGH14}
D.~Bravo, J.~Gillespie, and M.~Hovey.
\newblock The stable module category of a general ring.
\newblock {\em Preprint. arXiv:1405.5768}, 2014.

\bibitem[Bou72]{bourbaki}
N.~Bourbaki.
\newblock {\em Elements of mathematics. {C}ommutative algebra}.
\newblock Hermann, Paris; Addison-Wesley Publishing Co., Reading, MA, 1972.
\newblock Translated from the French.

\bibitem[BP17]{BP17}
D.~Bravo and M.~A. P\'{e}rez.
\newblock Finiteness conditions and cotorsion pairs.
\newblock {\em J. Pure Appl. Algebra}, 221(6):1249--1267, 2017.

\bibitem[BP19]{BravoParra}
D.~Bravo and C.~E. Parra.
\newblock Torsion pairs over {{\(n\)}}-hereditary rings.
\newblock {\em Commun. Algebra}, 47(5):1892--1907, 2019.

\bibitem[Bro75]{Brown}
K.~S. Brown.
\newblock {Homological criteria for finiteness}.
\newblock {\em {Comment. Math. Helv.}}, 50:129--135, 1975.

\bibitem[Cos94]{Costa94}
D.~L. Costa.
\newblock Parameterizing families of non-{Noetherian} rings.
\newblock {\em Commun. Algebra}, 22(10):3997--4011, 1994.

\bibitem[Dic66]{Dickson66}
S.~E. Dickson.
\newblock A torsion theory for {A}belian categories.
\newblock {\em Trans. Amer. Math. Soc.}, 121:223--235, 1966.

\bibitem[DKM97]{DKM97}
D.~E. Dobbs, S.-E. Kabbaj, and N.~Mahdou.
\newblock {{\(n\)}}-coherent rings and modules.
\newblock In {\em Commutative ring theory. Proceedings of the 2nd international
  conference, F\`es, Morocco, June 5--10, 1995}, pages 269--281. New York, NY:
  Marcel Dekker, 1997.

\bibitem[DKMS99]{DKMS99}
D.~E. Dobbs, S.-E. Kabbaj, N.~Mahdou, and M.~Sobrani.
\newblock When is {$D+M$} $n$-coherent and an ($n$, $d$)-domain?
\newblock In D.~E. Dobbs, M.~Fontana, and S.-E. Kabbaj, editors, {\em Advances
  in Commutative Ring Theory}, chapter~17, pages 257--270. CRC Press / Taylor
  \& Francis, 1999.

\bibitem[EJ00]{EJ00}
E.~E. Enochs and O.~M.~G. Jenda.
\newblock {\em Relative homological algebra}, volume~30 of {\em De Gruyter
  Expositions in Mathematics}.
\newblock Walter de Gruyter \& Co., Berlin, 2000.

\bibitem[ET01]{ET01}
P.~C. Eklof and J.~Trlifaj.
\newblock How to make {Ext} vanish.
\newblock {\em Bull. Lond. Math. Soc.}, 33(1):41--51, 2001.

\bibitem[{Gil}19]{GillespieDuality}
J.~{Gillespie}.
\newblock {Duality pairs and stable module categories}.
\newblock {\em {J. Pure Appl. Algebra}}, 223(8):3425--3435, 2019.

\bibitem[Gro57]{Tohoku}
A.~Grothendieck.
\newblock Sur quelques points d'alg\`ebre homologique.
\newblock {\em Tohoku Math. J. (2)}, 9:119--221, 1957.

\bibitem[GT06]{GT}
R.~G\"{o}bel and J.~Trlifaj.
\newblock {\em Approximations and endomorphism algebras of modules}, volume~41
  of {\em De Gruyter Expositions in Mathematics}.
\newblock Walter de Gruyter GmbH \& Co. KG, Berlin, 2006.

\bibitem[Gup69]{Gupta69}
R.~N. Gupta.
\newblock On f-injective modules and semi-hereditary rings.
\newblock {\em Proc. Natl. Inst. Sci. India, Part A}, 35:323--328, 1969.

\bibitem[HJ09]{HJ09}
H.~{Holm} and P.~{J{\o}rgensen}.
\newblock {Cotorsion pairs induced by duality pairs}.
\newblock {\em {J. Commut. Algebra}}, 1(4):621--633, 2009.

\bibitem[Lam99]{Lam99}
T.~Y. Lam.
\newblock {\em Lectures on modules and rings}, volume 189 of {\em Graduate
  Texts in Mathematics}.
\newblock Springer-Verlag, New York, 1999.

\bibitem[Meg70]{Megibben70}
C.~Megibben.
\newblock Absolutely pure modules.
\newblock {\em Proc. Amer. Math. Soc.}, 26:561--566, 1970.

\bibitem[Ste70]{Stenstrom70}
B.~Stenstr{\"o}m.
\newblock Coherent rings and {FP}-injective modules.
\newblock {\em J. Lond. Math. Soc., II. Ser.}, 2:323--329, 1970.

\bibitem[Ste75]{Stenstrom75}
B.~Stenstr\"om.
\newblock {\em Rings of quotients}, volume 217 of {\em Die Grundlehren der
  mathematischen Wissenschaften}.
\newblock Springer-Verlag, New York-Heidelberg, 1975.
\newblock An introduction to methods of ring theory.

\bibitem[Zhu11]{Zhu2012}
Z.~Zhu.
\newblock On {$n$}-coherent rings, {$n$}-hereditary rings and {$n$}-regular
  rings.
\newblock {\em Bull. Iranian Math. Soc.}, 37(4):251--267, 2011.

\bibitem[Zhu14]{Zhu14}
Z.~M. Zhu.
\newblock {Almost \(F\)-injective modules and almost flat modules}.
\newblock {\em {Int. Electron. J. Algebra}}, 16:115--126, 2014.

\end{thebibliography}

\end{document}